\documentclass{amsart}
\usepackage[leqno]{amsmath}
\usepackage{amsfonts}
\usepackage{amsthm}
\usepackage{amssymb}
\usepackage{amscd}
\usepackage[utf8]{inputenc}
\usepackage[T1]{fontenc}
\usepackage[mathscr]{eucal}
\usepackage{indentfirst}
\usepackage{graphicx}
\numberwithin{equation}{section}
\usepackage{multirow}
\usepackage{mathtools}
\usepackage{caption}
\usepackage{setspace}
\usepackage{tikz-cd}
\usepackage{multicol}
\usepackage[colorlinks=true,linkcolor=blue,citecolor=blue,urlcolor=blue]{hyperref}
\usepackage{comment}

\usepackage[style=alphabetic, backend=biber, isbn=false,
  doi=false,
  url=false]{biblatex}
\newcommand{\bibhack}[1]{}

\theoremstyle{plain}
\newtheorem*{theorem*}{Theorem}
\newtheorem*{cor*}{Corollary}
\newtheorem*{lem*}{Lemma}
\newtheorem{theorem}{Theorem}[section]

\newtheorem{lemma}[theorem]{Lemma}

\newtheorem{cor}[theorem]{Corollary}
\newtheorem{proposition}[theorem]{Proposition}
\newtheorem{maintheorem}{Theorem}
\newtheorem{maincor}[maintheorem]{Corollary}

 \theoremstyle{definition}

\newtheorem*{Def*}{Definition}
\newtheorem{Conj}[theorem]{Conjecture}
\newtheorem{remark}[theorem]{Remark}

\newtheorem{?}[theorem]{Problem}

\theoremstyle{plain}
\newtheorem{innercustomgeneric}{\customgenericname}
\providecommand{\customgenericname}{}
\newcommand{\newcustomtheorem}[2]{%
  \newenvironment{#1}[1]
  {%
   \renewcommand\customgenericname{#2}%
   \renewcommand\theinnercustomgeneric{##1}%
   \innercustomgeneric
  }
  {\endinnercustomgeneric}
}

\newcustomtheorem{customthm}{Theorem}
\newcustomtheorem{customtheorem}{Theorem}
\newcustomtheorem{customlemma}{Lemma}
\newcustomtheorem{customcor}{Corollary}
\newcustomtheorem{customconj}{Conjecture}

\newcommand{\abs}[1]{\left \lvert #1 \right \rvert}

\newcommand{\diag}{{\rm diag}}

\newcommand{\vol}{{\rm vol}}

\newcommand{\setvert}{\,\vert \,}

\newcommand{\R}{\mathbb{R}}

\newcommand{\s}[1]{\mathbb{S}^{#1}}
\newcommand{\cp}{\mathbb{CP}}

\newcommand{\II}{\mathrm{II}}

\newcommand{\norm}[1]{\left\lVert#1\right\rVert}

\newcommand{\bb}{\mathbb}
\newcommand{\Tr}{{\rm Tr}}

\renewcommand{\O}{{\rm O}}

\newcommand{\TE}{{T_E}}
\newcommand{\hatTE}{{\widehat T_E}}

\newcommand{\TEF}{{T_{E,F}}}
\newcommand{\hatTEF}{{\widehat T_{E,F}}}

\newcommand{\Gr}{{\rm Gr}}
\newcommand{\ZI}{{Z_I}}
\newcommand{\ZII}{{Z_{II}}}
\newcommand{\SO}{{\rm SO}}
\newcommand{\SU}{{\rm SU}}

\newcommand{\Id}{{\rm Id}}
\newcommand{\so}{\mathfrak{so}}
\newcommand{\kpq}{\mathfrak{k}_{(p,q)}}
\newcommand{\Spin}{{\rm Spin}}

\newcommand{\mpq}{\mathfrak{m}_{(p,q)}}
\newcommand{\Hess}{{\rm Hess}}

\newcommand{\Span}{{\rm span}}
\newcommand{\Ad}{{\rm Ad}}
\newcommand{\W}{\mathcal{W}}
\newcommand{\B}{\mathcal{B}}

\newcommand{\GrM}{\Gr_2(M_N)}
\newcommand{\D}{\mathcal{D}}

\title[Positive Curvature on Products of Spheres]{Positive Sectional Curvature and Circle Symmetry on Products of Spheres
    }
\author{Dennis Wulle}
\date{\today}

\begin{document}
\begin{abstract}
We construct metrics with positive sectional curvature on $\bb S^n\times\bb S^n$ for $n=2,3,6,7$.
For $n=6,7$ the isometry group of our metrics contains a subgroup isomorphic to $\SU(2)$, whereas
for $n=2,3$ the isometry group of any positively curved metric is finite. In particular,
$\bb S^7\times\bb S^7$ is a counterexample to  Hopf's Euler characteristic conjecture even in the presence of an
isometric circle action.
\end{abstract}

\maketitle

\section{Introduction}
There are two famous conjectures by Hopf on Riemannian manifolds with positive sectional curvature:
\begin{Conj}\label{intro:conj:hopfeuler}
 A closed and even-dimensional Riemannian manifold with positive sectional curvature has positive Euler characteristic.
\end{Conj}

\begin{Conj}\label{intro:conj:hopfproduct}
The manifold $\bb S^2 \times \bb S^2$ admits no metric with positive sectional curvature.
\end{Conj}
While little progress was
made on these questions in full generality, the \emph{Grove symmetry program} led to a series of
results confirming the first conjecture under ever-smaller symmetry assumptions. In particular, Kennard, Wiemeler and Wilking proved Hopf's Euler characteristic
conjecture for manifolds of symmetry rank at least
five~\cite{KennardWiemelerWilking21}, and Nienhaus later showed that
rank four suffices~\cite{Nienhaus22}. In recent work \cite{NienhausWulle26}, Nienhaus and the author reached rank three by developing a new proof using equivariant
localization.
Brendle and Hung recently settled
Conjecture~\ref{intro:conj:hopfproduct} by constructing a metric of
positive sectional curvature on $\bb S^2\times\bb S^2$~\cite{BH}.

We prove
\begin{maintheorem}\label{intro:thm:main}\mbox{}
    \begin{enumerate}
        \item For $n\in\{2,3,6,7\}$ the manifold $\bb S^n\times\bb S^n$ admits a metric with positive
        sectional curvature.
        \item For $n\in\{6,7\}$ this metric can be chosen such that its isometry group contains a
        subgroup isomorphic to $\SU(2)$.
    \end{enumerate}
\end{maintheorem}
For $n=2,3$ no such symmetry is possible: the isometry group of any positively curved metric on
$\bb S^n\times\bb S^n$ is finite, since a simply connected positively curved $4$-manifold with an isometric circle
action is homeomorphic to $\bb S^4$ or $\cp^2$ \cite{HsiangKleiner89}, and a positively curved
$6$-manifold with an isometric circle action has positive Euler characteristic \cite{PuttmannSearle02}.
Since $\chi(\bb S^7\times\bb S^7)=0$, we obtain
\begin{maincor}\label{intro:cor:hopf}
    There is a closed $14$-dimensional manifold with positive sectional curvature and an effective
    isometric circle action whose Euler characteristic vanishes. In particular, the Hopf conjecture
    fails, even under the assumption of an isometric circle action.
\end{maincor}
Together with \cite{NienhausWulle26}, the Hopf conjecture with $T^d$-symmetry holds for $d\ge3$ and
fails for $d\le1$; only the case of a $2$-torus remains open.

Theorem~\ref{intro:thm:main} contains some known cases. For $n=2$ it recovers the theorem of
Brendle and Hung \cite{BH}; in fact our construction follows theirs and contains $n=2$ as a special
case.

A metric with positive sectional curvature on $\bb S^3\times\bb S^3$ was announced in
\cite{GuoFangLu26}.

We developed our construction independently of the contemporaneous
work of Li and Petersen~\cite{LiPetersen26}. Their construction gives
a positively curved metric on $\bb S^7\times\bb S^7$ and, by restriction
to a totally geodesic submanifold, on $\bb S^3\times\bb S^3$ as well.

To the knowledge of
the author, metrics with positive sectional curvature on $\bb S^6\times\bb S^6$ were not known
before. Since $\chi(\bb S^6\times\bb S^6)=4$, these examples are consistent with Hopf's conjecture.
However, they are related to a generalized question of Hopf: Amann and Kennard showed that a
product $N\times N$ with sufficiently large torus symmetry does not admit positive sectional
curvature \cite{AmannKennard17}, as evidence that no such product does. The example of Brendle and
Hung and Theorem~\ref{intro:thm:main} show that this fails in general, and by
Theorem~\ref{intro:thm:main}(2) it still fails in the presence of an isometric $\SU(2)$-action.

Our construction, as well as those of \cite{BH} and \cite{LiPetersen26}, starts from the Cheeger
deformation \cite{Cheeger73} of the round product metric along the diagonal action of $\SO(n+1)$.
Its curvature was studied in detail by M\"uter \cite{Mueter87}, see also \cite{Ziller09}, and for
$n=2$ Bettiol used it to construct metrics with positive biorthogonal curvature on
$\bb S^2\times\bb S^2$ \cite{Bettiol14}. Products of spheres have also been studied under other
weaker curvature conditions, for instance positive second intermediate Ricci curvature
\cite{DeVitoDGRV25}.

\medskip
The construction has three steps.

\emph{Step 1.} The Cheeger deformation $\hat g_s$ of the round product metric along the diagonal
$\SO(n+1)$-action has nonnegative sectional curvature. Its zero curvature planes are exactly the
tangent planes of two families of flat totally geodesic tori: the \emph{common circle tori}
$S(E)\times S(E)$ and the \emph{orthogonal circle tori} $S(E)\times S(F)$, where $E\perp F$ are
$2$-planes in $\R^{n+1}$. Along both families the sectional curvature has positive definite normal
Hessian (Section~\ref{sec:step1}).

\emph{Step 2.} For $n\ge3$ we fix $s>1$ and perturb $\hat g_s$ by a symmetric $2$-tensor induced by
an ambient $4$-form $\Omega\in\Lambda^4(\R^{n+1})^\ast$. This removes exactly the zero planes tangent to
orthogonal circle tori with $\Omega(E,F)\ne0$ and keeps the common circle tori. For $n=3$ we take
the volume form, which does not vanish on any orthogonal pair. For $n=6,7$ we take the coassociative
and the Cayley form; for the remaining orthogonal pairs the projections of the rotations $J_E,J_F$ to
the Lie algebra of $G_2$ resp.\ $\Spin(7)$ do not commute, so a Cheeger deformation along $G_2$
resp.\ $\Spin(7)$ removes them (Section~\ref{sec:step2}).

\emph{Step 3.} The remaining zero planes are tangent to the common
circle tori. On each such torus the first variation of sectional
curvature on its tangent planes has mean zero. It can therefore be
nonnegative everywhere only if it vanishes identically. We achieve
this by choosing a first-order metric perturbation whose restriction
to each torus has constant angular coefficients.

Following Brendle and Hung, we study the minimum of the curvature on
disks normal to this family of planes in the Grassmann bundle. We
arrange that its quadratic coefficient $q$ is positive except on the
tangent planes of a single torus, where $q$ vanishes. A shear makes
the cubic coefficient $b$ positive on those planes
(Section~\ref{sec:step3}).
For $n=6,7$ all choices can be made invariant under a subgroup
$\SU(2)\subset G_2\subset\Spin(7)$, which gives Theorem~\ref{intro:thm:main}(2).

\medskip
\noindent\textbf{Acknowledgements.} The author acknowledges support by the Alexander von Humboldt
Foundation through Gustav Holzegel's Alexander von Humboldt Professorship endowed by the Federal
Ministry of Education and Research and by the Deutsche Forschungsgemeinschaft (DFG, German Research
Foundation) under Germany's Excellence Strategy EXC 2044/2 --390685587, Mathematics M\"unster:
Dynamics--Geometry--Structure.

\medskip
\noindent\textbf{AI disclosure.} The construction of the metrics in Theorem~\ref{intro:thm:main}
and its proof were first obtained with OpenAI's ChatGPT-6-Astra. Anthropic's Claude was used to assist
with the exposition of this article. All statements and proofs were checked by the author.

\section{Preliminaries}
We first recall the curvature formula for a Cheeger deformation, which we use to identify the zero-curvature planes of the deformed product metric. We then turn to curvature variations along flat totally geodesic surfaces. Since a plane of least curvature may move under a perturbation, we also record a lemma for minimizing curvature on disks transverse to the zero set in the Grassmann bundle.

\subsection{Cheeger deformations}\label{cheeger:subsec:cheeger}

Let a compact Lie group $G$ act effectively and isometrically on $(M,g)$,
and equip $G$ with a bi-invariant metric $Q$. For $s>0$, the Cheeger
deformation $\hat g_s$ is the metric induced by the Riemannian submersion
\[
  \pi\colon (M\times G,g\oplus s^{-1}Q)\longrightarrow(M,\hat g_s),
  \qquad (p,a)\longmapsto a^{-1}p.
\]
We set $\hat g_0=g$. Writing $B^\ast$ for the
action field generated by $B\in\mathfrak g$, we have, for $W\in T_pM$,
\[
  \hat g_s(W,W)=\min_{B\in\mathfrak g}
  \bigl\{\|W+B^\ast(p)\|_g^2+s^{-1}\|B\|_Q^2\bigr\}.
\]

\begin{lemma}\label{cheeger:lem:deformationisometries}
An isometry $h$ of $(M,g)$ acts isometrically on $(M,\hat g_s)$ if
it normalizes $G$ and conjugation by $h$ preserves $Q$.
\end{lemma}
\begin{proof}
The map $(p,a)\mapsto(hp,hah^{-1})$ is an isometry of
$(M\times G,g\oplus s^{-1}Q)$ covering $h$ under $\pi$.
\end{proof}

At $p\in M$, let $\mathfrak k_p$ be the Lie algebra of the isotropy group and put
$\mathfrak m_p=\mathfrak k_p^{\perp_Q}$. Write $X=X^h+U^\ast(p)$,
where $X^h$ is $g$-orthogonal to the orbit and $U\in\mathfrak m_p$.
Define the orbit tensor $P_s$ on $\mathfrak m_p$ and the metric tensor
$C_s$ on $T_pM$ by
\[
  Q(P_sU,V)=\hat g_s(U^\ast,V^\ast),\qquad
  g(C_sX,Y)=\hat g_s(X,Y),
\]
and put $P=P_0$.

\begin{proposition}[{\cite[Proposition~1.1 and (1.2)]{Ziller09}}]
\label{cheeger:prop:tensors}
The tensors $P_s$ and $C_s$ satisfy
\[
  P_s=P(\Id+sP)^{-1},\qquad
  C_sX=X^h+\bigl((\Id+sP)^{-1}U\bigr)^\ast.
\]
The horizontal lift of $C_s^{-1}X=X+s(PU)^\ast$ at $(p,e)$ is
$\widetilde X=(X,-sPU)$.
\end{proposition}

For linearly independent $X=X^h+U^\ast$ and $Y=Y^h+V^\ast$, put
$\sigma=\Span\{X,Y\}$ and $\sigma_s=C_s^{-1}\sigma$. Write
$k_g(X,Y)=R_g(X,Y,Y,X)$ for the curvature numerator. O'Neill's
formula~\cite{ONeill66} gives
\begin{equation}\label{cheeger:eq:curvature}
  k_{\hat g_s}(C_s^{-1}X,C_s^{-1}Y)
  =k_g(X,Y)+\frac{s^3}{4}\|[PU,PV]\|_Q^2
   +3\|A_{\widetilde X}\widetilde Y\|^2,
\end{equation}
where $A$ is the O'Neill tensor of $\pi$ and the last norm is taken
with respect to $g\oplus s^{-1}Q$; see also
\cite[Proposition~1.3]{Ziller09}.

If $\sec_g\ge0$, all three terms on the right are nonnegative.
Thus $\sec_{\hat g_s}\ge0$, and $\sigma_s$ has zero sectional
curvature precisely when
\[
  \sec_g(\sigma)=0,\qquad [PU,PV]=0,\qquad
  A_{\widetilde X}\widetilde Y=0.
\]
\subsection{Curvature variations and normal minimization}
\begin{proposition}\label{prelim:prop:flatsurfaces}
    Let $(M,g)$ be a Riemannian manifold, $S\subset M$ a totally geodesic, intrinsically flat
    surface, and $X=\partial_\alpha$, $Y=\partial_\beta$ for affine coordinates $(\alpha,\beta)$
    on $S$.
    \begin{enumerate}
        \item For every $x\in S$ the plane $T_xS$ is a critical point of $\sec_g$ with value $0$.
        \item Let $h$ be a symmetric $2$-tensor with $h(TS,\nu S)=0$ along $S$ such that
        $g'=g+2h$ is Riemannian. Then $g'$ induces on $S$ the metric $g\vert_S+2h\vert_S$ and the
        same normal bundle, and $g'(\II'(X,Y),\nu)=-(\nabla_\nu h)(X,Y)$ for $\nu\perp S$.
        \item For every symmetric $2$-tensor $k$ we have along $S$
        $$\tfrac{d}{ds}\big\vert_0R_{g+sk}(X,Y,Y,X)=XY\,k(X,Y)-\tfrac12\big(YY\,k(X,X)+XX\,k(Y,Y)\big).$$
    \end{enumerate}
\end{proposition}
\begin{proof}
    Since $S$ is intrinsically flat and totally geodesic, the
Gauss--Codazzi equations give $R(X,Y,Z,W)=0$ for every $x\in S$,
all $X,Y,Z\in T_xS$, and every $W\in T_xM$. Furthermore,
     $\nabla$ preserves $TS$ and $\nu S$
    along $S$. (1) By the previous discussion $\sec_g(T_xS)=0$. In vertical directions the
    derivative of $\sec_g$ is $2R(\nu,Y,Y,X)/\abs{X\wedge Y}^2=0$, parallel transport along $S$
    preserves $TS$, and in a horizontal normal direction the second Bianchi identity writes
    $(\nabla_\nu R)(X,Y,Y,X)$ as derivatives along $S$ of terms with exactly one normal entry,
    which vanish. (2) By the exact formula
    $2g'(\nabla'_XY-\nabla_XY,Z)=(\nabla_Xh')(Y,Z)+(\nabla_Yh')(X,Z)-(\nabla_Zh')(X,Y)$ for
    $h'=g'-g$ \cite[(27)]{BH}, applied with $h'=2h$, $X,Y\in TS$ and $Z=\nu$, the first two terms
    vanish since $h(TS,\nu S)=0$ and $\nabla$ preserves $TS$ and $\nu S$; the remaining claims are
    immediate. (3) By \cite[Lemma~4.1]{Strake87}, the first variation of $R(X,Y,Y,X)$ on $T_xS$
    equals that of the induced variation $g\vert_S+s\,k\vert_S$ on $S$. Since $g\vert_S$ is flat
    with constant coefficients in the affine coordinates, \cite[(1), (2)]{Strake87} gives
    $XY\,k(X,Y)-\frac12\big(YY\,k(X,X)+XX\,k(Y,Y)\big)$.
\end{proof}

\begin{lemma}[{\cite[Section~2]{BH}}]\label{prelim:lem:normalmin}
    Let $Z$ be a compact submanifold of a manifold $\mathcal N$ with tubular coordinates $(z,w)$, and
    let $u(z,w,t)$ be a smooth function, $t$ in a neighbourhood of $0\in\R^m$, such that $u(z,0,0)=0$,
    $\partial_wu(z,0,0)=0$ and $H=\partial_w^2u(z,0,0)$ is positive definite for $z\in Z$. Then there is
    $r>0$ such that for all sufficiently small $t$ the function $u(z,\cdot,t)$ has a unique minimum point
    on $\{\norm w\le r\}$; it is an interior point and depends smoothly on $(z,t)$.

    Now let $m=1$, write $u=u^{(0)}+t\,u^{(1)}+t^2u^{(2)}+t^3u^{(3)}+O(t^4)$, assume $u^{(1)}(z,0)=0$, put
    $\bar w=-H^{-1}\partial_wu^{(1)}(z,0)$ and
    \begin{align*}
        q&=u^{(2)}+\tfrac12\,\partial_wu^{(1)}[\bar w],\\
        b&=u^{(3)}+\partial_wu^{(2)}[\bar w]+\tfrac12\,\partial_w^2u^{(1)}[\bar w,\bar w]
           +\tfrac16\,\partial_w^3u^{(0)}[\bar w,\bar w,\bar w],
    \end{align*}
    evaluated at $(z,0)$. Then the minimum value is $t^2q(z)+t^3b(z)+O(t^4)$, uniformly in $z\in Z$.
    The coefficient $q$, and the coefficient $b$ at points where $q=dq=0$, do not change if
    $u(\cdot,t)$ is replaced by $\rho_t\cdot u(F_t(\cdot),t)$, where $F_t$ are diffeomorphisms between
    open subsets of $\mathcal N$ and $\rho_t>0$ are functions, both depending smoothly on $t$, with
    $F_0\vert_Z=\Id$ and $\rho_0\vert_Z=1$; this includes changes of the tubular coordinates.
\end{lemma}
\begin{proof}
    Since $H$ is positive definite and $Z$ is compact, there is $r>0$ such that $\partial_w^2u$ is
    uniformly positive definite on $\{\norm w\le r\}$ for small $t$, and the implicit function theorem
    applied to $\partial_wu=0$ gives a unique critical point with $\norm w<r$, depending smoothly on
    $(z,t)$; by convexity it is the unique minimum point. For $m=1$ it equals $t\bar w+O(t^2)$, and
    inserting it into the Taylor expansion of $u$ gives the minimum value; compare
    \cite[Lemma~2.1 and Theorem~2.11]{BH}.

    The function $\tilde u=\rho_t\cdot u(F_t(\cdot),t)$ satisfies the same hypotheses. Let $\tilde w=O(t)$
    be its minimum point over $z$ and $(z',w')=F_t(z,\tilde w)$. Then $w'=O(t)$ and
    $z'=z+t\eta+O(t^2)$ with $\eta\in T_zZ$. Since $u^{(0)}$ vanishes to second and $u^{(1)}$ to first
    order along $Z$, the function $u$ and its $z$-derivatives are $O(t^2)$ at $(z',w')$; as
    $\partial_wF_t$ is invertible, the critical point equation for $\tilde u$ gives
    $\partial_wu(z',w',t)=O(t^2)$. By the uniform convexity, $u(z',w',t)$ differs from the minimum of
    $u(z',\cdot,t)$ by $O(t^4)$. With $\rho_t(z,\tilde w)=1+tc+O(t^2)$ we prove invariance by
    \begin{align*}
        \min\tilde u(z,\cdot,t)&=(1+tc)\big(t^2q(z')+t^3b(z')\big)+O(t^4)\\
      &=t^2q(z)+t^3\big(b(z)+dq(\eta)+c\,q(z)\big)+O(t^4).\qedhere
    \end{align*}
\end{proof}

\section{Step 1: The Cheeger deformation}\label{sec:step1}
We set $N = n+1$ and apply the Cheeger deformation of Section~\ref{cheeger:subsec:cheeger} to $M_N = \bb S^{N-1} \times \bb S^{N-1}$. At $(p,q) \in M_N$, we have $T_{(p,q)}M_N = p^\perp \oplus q^\perp$. The metric $g$ is defined to be the round metric on each factor, i.e.\ for $(u,v), (u',v') \in T_{(p,q)}M_N$ we have $$g((u,v),(u',v')) = \langle u,u' \rangle + \langle v,v' \rangle$$
where $\langle\cdot,\cdot\rangle$ denotes the Euclidean inner product on $\R^N$. For two tangent vectors $X = (u_1,v_1)$ and $Y = (u_2,v_2)$ the curvature numerator of the corresponding plane is given by $$k_g(X,Y) = \norm{u_1 \wedge u_2}^2 + \norm{v_1 \wedge v_2}^2.$$
$k_g(X,Y)$ vanishes if and only if $u_1\wedge u_2=0$ and $v_1\wedge v_2=0$, i.e.\ both projections
of $\Span\{X,Y\}$ to the two factors have rank at most one. Since the plane is $2$-dimensional, both
have rank one, so after a change of basis $X = (u,0), \quad Y = (0,v)$.
Therefore the product metric has a large set of zero curvature planes. We classify the planes that stay flat under the diagonal Cheeger deformation.

For $A,B \in \mathfrak{so}(N)$ let $Q(A,B) = -\frac12 \Tr(AB)$. Denote by $\hat g_s$ the Cheeger deformation of $g$ along the diagonal $\SO(N)$-action.

\begin{lemma}\label{cheeger:lem:isometries}
    The diagonal action of $\O(N)$, the antipodal map on each factor and the interchange of the two
    factors act by isometries of $\hat g_s$.
\end{lemma}
\begin{proof}
    These maps are isometries of $g$ which normalize the diagonal $\SO(N)$-action, and conjugation
    by them preserves $Q$. Hence the claim follows from Lemma~\ref{cheeger:lem:deformationisometries}.
\end{proof}

At $(p,q)\in M_N$, the action field of $A\in\so(N)$ is
$A^\ast=(Ap,Aq)$, so $\kpq=\{A\in\so(N):Ap=Aq=0\}$.
For $X=(u,v)=X^h+U^\ast$ with $U\in\mpq$, we have
\[
    PU=up^T-pu^T+vq^T-qv^T.
\]
Indeed, pairing the right-hand side with any $A\in\so(N)$ using $Q$
gives $\langle u,Ap\rangle+\langle v,Aq\rangle=g(X,A^\ast)$.
This vanishes on $\kpq$ and equals $Q(PU,A)$ on $\mpq$.
Taking $X=B^\ast=(Bp,Bq)$ for $B\in\mpq$ gives
\[
    P(B)=BS+SB,\qquad S=pp^T+qq^T.
\]

For a two-plane $E\subset\R^N$, write $S(E)=E\cap\bb S^{N-1}$.
For two-planes $E,F$, set $\TEF=S(E)\times S(F)$.
We call $\TE=S(E)\times S(E)$ the \emph{common circle torus} of $E$.
When $E\perp F$, we call $\TEF$ an \emph{orthogonal circle torus}.

For an embedded surface $T\subset M_N$, write
\[
  \widehat T=\{(x,T_xT):x\in T\}\subset\Gr_2(M_N).
\]
Let $\ZI=\bigcup_E\hatTE$ and $\ZII=\bigcup_{E\perp F}\hatTEF$.
For $N=3$, the set $\ZII$ is empty.

\begin{lemma}\label{cheeger:lem:zeroplanes}
    For every $s>0$, the zero-curvature set of $\hat g_s$ is
    $\ZI\cup\ZII$.
\end{lemma}

\begin{proof}
    Fix $x=(p,q)$ and write a plane in $T_xM_N$ as $C_s^{-1}\sigma$.
    By \eqref{cheeger:eq:curvature}, if $C_s^{-1}\sigma$ is flat for
    $\hat g_s$, then $\sigma$ is flat for the round product metric.
    It therefore suffices to consider mixed planes
    $\sigma=\Span\{X,Y\}$ with $X=(u,0)$ and $Y=(0,v)$.

    Write $X=X^h+U^\ast$ and $Y=Y^h+V^\ast$. By M\"uter's criterion
    for mixed planes \cite[discussion following Corollary~1.4]{Ziller09},
    $C_s^{-1}\sigma$ is flat if and only if $[PU,PV]=0$.
    Set $E=\Span\{p,u\}$ and $F=\Span\{q,v\}$, so that
    $\sigma=T_x\TEF$. The skew endomorphisms
    \[
        PU=up^T-pu^T,\qquad PV=vq^T-qv^T
    \]
    have images $E,F$ and kernels $E^\perp,F^\perp$, respectively.
    If they commute, then $PU$ preserves $F=\operatorname{im}PV$.
    Its restriction to the two-plane $F$ is skew-symmetric, hence
    either zero or invertible. In the first case $F\subset E^\perp$.
    In the second $F=PU(F)\subset E$, so $F=E$.
    Conversely, if $E\perp F$, both compositions vanish, and if
    $E=F$, both endomorphisms lie in the abelian algebra $\so(E)$.

    It remains to identify $C_s^{-1}\sigma$ in these two cases.
    If $E\perp F$, then $(PU)^\ast=X$ and $(PV)^\ast=Y$ at $x$,
    so $C_s^{-1}$ acts on $\sigma$ by the scalar $1+s$.
    If $E=F$, both action fields are tangent to $\TE$ at $x$.
    Thus $C_s^{-1}X=X+s(PU)^\ast$ and $C_s^{-1}Y=Y+s(PV)^\ast$
    lie in $T_x\TE=\sigma$. In either case $C_s^{-1}\sigma=\sigma$,
    which proves the claim.
\end{proof}

We next show that these tori are totally geodesic and compute their induced metrics.

\begin{lemma}\label{cheeger:lem:totallygeodesic}
    For every $2$-plane $E\subset\R^N$ the torus $\TE$ is totally geodesic for $\hat g_s$, and along
    $\TE$ its tangent bundle is orthogonal to $E^\perp\oplus E^\perp$. For orthogonal $2$-planes
    $E,F\subset\R^N$ the torus $\TEF$ is totally geodesic for $\hat g_s$.
\end{lemma}
\begin{proof}
    Let $R_E$ act as $\Id$ on $E$ and as $-\Id$ on $E^\perp$.
    By Lemma~\ref{cheeger:lem:isometries}, $(R_E,R_E)$ is an
    isometry with fixed point set $\TE$. Thus $\TE$ is totally
    geodesic. Along $\TE$, its tangent space and
    $E^\perp\oplus E^\perp$ are the two eigenspaces of the
    differential, hence are orthogonal.

    If $E\perp F$, then $\TEF$ is the common fixed point set of
    the isometries $(R_E,-R_E)$ and $(-R_F,R_F)$, so it too is
    totally geodesic.
\end{proof}

Let $E\subseteq \R^N$ be a $2$-dimensional subspace with orthonormal basis $\lbrace e_1, e_2\rbrace$. Set $J_E (e_1) = e_2$, $J_E(e_2) = -e_1$ and $J_E\vert_{E^\perp} = 0$. Then $J_E \in \so(N)$. For $(p,q) \in \TE$, we use the angular coordinates $p = e^{\alpha J_E}e_1$, $q = e^{\beta J_E} e_1$.
\begin{proposition}\label{cheeger:prop:commontorimetric}
    The metric induced by $\hat g_s$ on $\TE$ is
    $$\hat g_s\vert _{\TE} = \frac{1}{1+2s}((1+s)d\alpha^2 - 2s d\alpha d\beta + (1+s) d\beta ^2).$$
\end{proposition}
\begin{proof}
    Write $A=\partial_\alpha=(J_Ep,0)$ and
    $B=\partial_\beta=(0,J_Eq)$. For $X=aA+bB=X^h+U^\ast$,
    the formula for $PU$ gives $PU=(a+b)J_E$. Since
    $J_E^\ast=A+B$, Proposition~\ref{cheeger:prop:tensors} gives
    \[
        C_s^{-1}X=X+s(a+b)(A+B).
    \]
    Thus $C_s^{-1}$ preserves $T\TE$ and has matrix
    $\left(\begin{smallmatrix}1+s&s\\s&1+s\end{smallmatrix}\right)$
    in the $g$-orthonormal frame $(A,B)$. Its inverse is the matrix
    of $\hat g_s|_{\TE}$, namely
    \[
        \frac{1}{1+2s}
        \begin{pmatrix}1+s&-s\\-s&1+s\end{pmatrix}.
    \]
\end{proof}
Similarly, for orthogonal $2$-planes $E,F\subseteq\R^N$ with orthonormal bases $\{e_1,e_2\}$ and
$\{f_1,f_2\}$, define $J_E$ and $J_F$ as above, and use the angular coordinates
$p=e^{\alpha J_E}e_1$ and $q=e^{\beta J_F}f_1$ on $\TEF$.

\begin{lemma} \label{cheeger:lem:orthogonaltorimetric}
    The induced metric from $\hat g_s$ on $\TEF$ is given by
    $$\hat g_s \vert_\TEF = \frac{1}{1+s} (d\alpha^2 +d\beta^2).$$
\end{lemma}
\begin{proof}
    Here $A=\partial_\alpha=(J_Ep,0)$ and
    $B=\partial_\beta=(0,J_Fq)$. For $X=aA+bB=X^h+U^\ast$ we have
    $PU=aJ_E+bJ_F$. Since $E\perp F$, its action field at $(p,q)$
    is exactly $X$. Hence $C_s^{-1}X=(1+s)X$, so
    $\hat g_s|_{\TEF}=(1+s)^{-1}(d\alpha^2+d\beta^2)$.
\end{proof}

For the following we need
\begin{lemma}\label{cheeger:lem:Zsmooth}
    The sets $\ZI$ and $\ZII$ are smooth submanifolds of $\GrM$ of dimensions $\dim\ZI=2N-2$ and,
    for $N\ge4$, $\dim\ZII=4N-10$; for $N=3$ the set $\ZII$ is empty.
\end{lemma}
\begin{proof}
    Let $\mathcal S\subset\GrM$ be the space of mixed planes $\sigma=L_p\oplus L_q$ at points
    $(p,q)\in M_N$, where $L_x\subset T_x\bb S^{N-1}$ are lines. Then $\mathcal S$ is diffeomorphic to
    $\bb P(T\bb S^{N-1})\times\bb P(T\bb S^{N-1})$. Define
    $$\Phi\colon\mathcal S\to\Gr_2(\R^N)\times\Gr_2(\R^N),\qquad
      \big((p,q),L_p\oplus L_q\big)\mapsto(\R p\oplus L_p,\ \R q\oplus L_q).$$
    It is the product of two copies of the circle bundle $\bb P(T\bb S^{N-1})\to\Gr_2(\R^N)$,
    $(p,L)\mapsto\R p\oplus L$, whose fibre over $E$ consists of the pairs $(p,E\cap p^\perp)$ with
    $p\in S(E)$. Hence $\Phi$ is a smooth submersion with $2$-dimensional fibres. The diagonal
    $\Delta=\{(E,E)\setvert E\in\Gr_2(\R^N)\}$ and the orthogonal flag manifold
    $\mathcal F^\perp=\{(E,F)\setvert E\perp F\}\cong\O(N)/(\O(2)\times\O(2)\times\O(N-4))$ are smooth
    submanifolds of $\Gr_2(\R^N)\times\Gr_2(\R^N)$ of dimensions $2(N-2)$ and $2(N-2)+2(N-4)$. Since
    $\ZI=\Phi^{-1}(\Delta)$ and $\ZII=\Phi^{-1}(\mathcal F^\perp)$, and preimages of submanifolds under
    submersions are submanifolds, the claims follow.
\end{proof}

We finish the proof with the following
\begin{theorem}\label{cheeger:thm:hessian}
    The sectional curvature function $\sec_s \coloneqq \sec_{\hat g_s} \colon \GrM \to \bb R$ satisfies $\sec_s \ge 0$ and $\sec_s^{-1}(0) = Z = \ZI \cup \ZII$.

    Furthermore, for any $\sigma \in Z$ the following holds:
    \begin{enumerate}
        \item $d \sec_s \vert_\sigma = 0$,
        \item $\Hess_\sigma \sec_s$ is positive semidefinite and
        \item $\ker \Hess_\sigma \sec_s = T_\sigma Z$.
    \end{enumerate}
    In particular, $\Hess_\sigma \sec_s$ induces a positive definite quadratic form on the normal quotient $T_\sigma \Gr_2(M_N)/T_\sigma Z$.
\end{theorem}
\begin{proof}
    For tangent vectors $X=X^h+U^\ast=(u_X,v_X)$ and $Y=Y^h+V^\ast=(u_Y,v_Y)$ let
    $\tilde X=(X,-sPU)$ and $\tilde Y=(Y,-sPV)$ be the horizontal lifts of $C_s^{-1}X$ and
    $C_s^{-1}Y$, let $\D_s\colon\GrM\to\GrM$, $(x,\sigma)\mapsto(x,C_s^{-1}\sigma)$, and put
    $\W(X,Y)=(u_X\wedge u_Y,v_X\wedge v_Y)$ and $\B(X,Y)=[PU,PV]$. By \eqref{cheeger:eq:curvature},
    $$\sec_s\circ\D_s\big(\Span\{X,Y\}\big)=\frac{\norm{\W(X,Y)}^2+\frac{s^3}4\norm{\B(X,Y)}_Q^2
      +3\norm{A_{\tilde X}\tilde Y}^2}{\norm{C_s^{-1}X\wedge C_s^{-1}Y}^2_{\hat g_s}} .$$
    By Lemma~\ref{cheeger:lem:zeroplanes}, $\sec_s\ge0$ vanishes exactly on $Z$, which proves
    $\sec_s^{-1}(0)=Z$ and (1), (2). Since $C_s$ preserves $T\TE$ and $T\TEF$ by the proofs of
    Proposition~\ref{cheeger:prop:commontorimetric} and Lemma~\ref{cheeger:lem:orthogonaltorimetric},
    $\D_s$ is the identity on $Z$. Let $\sigma\in Z$. All three terms in the numerator vanish at
    $\sigma$, so $\Hess_\sigma(\sec_s\circ\D_s)$ is a positive multiple of the sum of the squares of
    the differentials of $\W$, $\B$ and $A_{\tilde X}\tilde Y$ (for a local smooth choice of $X,Y$).
    Hence its kernel contains $T_\sigma Z$ and is contained in $\ker d_\sigma\W\cap\ker d_\sigma\B$,
    and since $\D_s$ fixes $Z$ pointwise it suffices to show
    $\ker d_\sigma\W\cap\ker d_\sigma\B=T_\sigma Z$.

    Let $\sigma=\Span\{(u,0),(0,v)\}$ at $(p,q)$. Using parallel transport along curves in the base,
    a tangent vector of $\GrM$ at $\sigma$ is given by the base velocity and variations
    $X(t)=(u+ta,tb)$, $Y(t)=(tc,v+td)$ of the basis with $a,c\perp p,u$ and $b,d\perp q,v$, up to
    $O(t^2)$. Then $d_\sigma\W=(u\wedge c,b\wedge v)$, so $\ker d_\sigma\W$ is given by $b=c=0$,
    which is $T_\sigma\mathcal S$.

    On $\mathcal S$ near $\sigma$ let $E=\Span\{p,u\}$ and $F=\Span\{q,v\}$ be oriented by these bases.
    Identifying $\so(N)$ with $\Lambda^2\R^N$ via $\langle B,x\wedge y\rangle=\langle Bx,y\rangle$, that is
    $x\wedge y=yx^T-xy^T$, we have $PU=p\wedge u=J_E$ and $PV=q\wedge v=J_F$, so $\B=\beta\circ\Phi$ with
    $\beta(E,F)=[J_E,J_F]$ and $\Phi$ as in the proof of Lemma~\ref{cheeger:lem:Zsmooth}. Since $\Phi$
    is a submersion with $\ZI=\Phi^{-1}(\Delta)$ and $\ZII=\Phi^{-1}(\mathcal F^\perp)$, it suffices to
    show that $\ker d\beta$ is $T\Delta$ at $\Delta$ and $T\mathcal F^\perp$ at $\mathcal F^\perp$. The
    map $\beta$ is equivariant under the diagonal $\O(N)$-action and vanishes on its orbits $\Delta$
    and $\mathcal F^\perp$, so $d\beta$ vanishes on their tangent spaces. A tangent vector at $(E,F)$
    is a pair of linear maps $D_E\colon E\to E^\perp$, $D_F\colon F\to F^\perp$; subtracting a tangent
    vector of the orbit we may assume $D_E=0$. Put $D=D_F$. The derivative $\dot J$ of $J_F$ satisfies
    $\dot J\vert_F=DJ_F$ and $\dot J\vert_{F^\perp}=-(DJ_F)^T=J_FD^T$, and $d\beta(0,D)=[J_E,\dot J]$. If $F=E$,
    then $J_F=\pm J_E$ and for $x\in E$ we get $[J_E,\dot J]x=-DJ_FJ_Ex=\pm Dx$, since $J_E$ vanishes on
    $E^\perp$; hence $d\beta(0,D)=0$ forces $D=0$. If $F\perp E$, then for $f\in F$ we get
    $[J_E,\dot J]f=J_EDJ_Ff$, so $d\beta(0,D)=0$ forces $D(F)\perp E$, which is the condition for
    $(0,D)$ to be tangent to $\mathcal F^\perp$.
\end{proof}

\section{Step 2: Removing the orthogonal tori planes}\label{sec:step2}
This section removes the flat planes in $\ZII$. For $N=3$ the set $\ZII$ is empty, so let $N\ge4$, and
fix $s>1$. In Step~(1) we perturb $\hat g_s$ by a four-form $\Theta\in\Lambda^4(\R^N)^\ast$, and in
Step~(2) we show that for small $\Theta$ this removes exactly the planes of $\ZII$ with
$\Theta(E,F)\ne0$; here $s>1$ is essential. In Step~(3) we choose $\Theta=\epsilon\Omega$ with the
volume form, the coassociative form and the Cayley form for $N=4,7,8$; for $N=4$ this removes all
of $\ZII$. For $N=7,8$ the remaining planes are removed in Step~(4) by a Cheeger deformation along
$G_2$ resp.\ $\Spin(7)$.

\subsection{Step (1)}
For $\Theta\in\Lambda^4(\R^N)^\ast$, $(p,q)\in M_N$ and $W_i=(u_i,v_i)\in T_{(p,q)}M_N$ put
$$H_\Theta(W_1,W_2)=\tfrac12\big(\Theta(p,q,u_1,v_2)+\Theta(p,q,u_2,v_1)\big),\quad
  h_\Theta=z\,H_\Theta,\quad g_{s,\Theta}=\hat g_s+2h_\Theta ,$$
where $z=\langle p,q\rangle$. We equip $\Lambda^4(\R^N)^\ast$ with the norm induced by the Euclidean
inner product. Since $M_N$ is compact, $g_{s,\Theta}$ is a Riemannian metric for $\norm{\Theta}$
sufficiently small, and we always assume this. For orthogonal $2$-planes $E,F$, oriented by
$J_E,J_F$, we write $\Theta(E,F)=\Theta(p,q,J_Ep,J_Fq)$ for $p\in S(E)$, $q\in S(F)$; this does
not depend on the choice of $p$ and $q$.

\begin{lemma}\label{torusremoving:lem:isometries}
    Let $A\in\O(N)$, $\alpha,\beta\in\{\pm1\}$ and $\Phi(p,q)=(\alpha Ap,\beta Aq)$. Then
    $\Phi$ is an isometry of $\hat g_s$ and $\Phi^\ast h_\Theta=\alpha\beta\,h_{A^\ast\Theta}$.
    In particular $\Phi$ is an isometry of $g_{s,\Theta}$ if $\alpha\beta\,A^\ast\Theta=\Theta$.
\end{lemma}
\begin{proof}
    $\Phi$ is an isometry of $\hat g_s$ by Lemma~\ref{cheeger:lem:isometries}. Moreover
    $z\circ\Phi=\alpha\beta\,z$ and, since $d\Phi(u,v)=(\alpha Au,\beta Av)$,
    $H_\Theta(d\Phi W_1,d\Phi W_2)_{\Phi(p,q)}=H_{A^\ast\Theta}(W_1,W_2)_{(p,q)}$.
\end{proof}

\begin{lemma}\label{torusremoving:lem:zgradient}
    For every $s>0$ the $\hat g_s$-gradient of $z$ is $Z=(q-zp,p-zq)$, and $\norm{Z}^2_{\hat g_s}=2(1-z^2)$.
\end{lemma}
\begin{proof}
    $Z$ is the gradient of $z$ for the product metric $g$. Since $z$ is invariant under the diagonal
    $\SO(N)$-action, $Z$ is $g$-orthogonal to the orbits, so $(Z,0)$ is horizontal for
    $\pi\colon M_N\times\SO(N)\to M_N$ and $z\circ\pi$ has gradient $(Z,0)$ for $g\oplus s^{-1}Q$.
    Hence $\pi_\ast(Z,0)=Z$ is the $\hat g_s$-gradient of $z$, and
    $\norm{Z}^2_{\hat g_s}=dz(Z)=2(1-z^2)$.
\end{proof}

\begin{lemma}\label{torusremoving:lem:TE}
    Let $E\in\Gr_2(\R^N)$. Then $\TE$ is flat and totally geodesic for $g_{s,\Theta}$ with induced
    metric $\hat g_s\vert_{\TE}$, and the splitting $T_{(p,q)}M_N=T\TE\oplus(E^\perp\oplus E^\perp)$
    is $g_{s,\Theta}$-orthogonal. Moreover $h_\Theta(X,\cdot)=0$ and $(\nabla_\nu h_\Theta)(X,Y)=0$
    along $\TE$ for $X,Y\in T\TE$ and $\nu\in E^\perp\oplus E^\perp$.
\end{lemma}
\begin{proof}
    With $R_E$ as in the proof of Lemma~\ref{cheeger:lem:totallygeodesic}, the isometry
    $(p,q)\mapsto(R_Ep,R_Eq)$ of $\hat g_s$ fixes $\TE$ pointwise and acts by $-1$ on
    $E^\perp\oplus E^\perp$, so the splitting is $\hat g_s$-orthogonal; $\TE$ is totally geodesic and
    flat for $\hat g_s$ by Lemma~\ref{cheeger:lem:totallygeodesic} and
    Proposition~\ref{cheeger:prop:commontorimetric}. Let $(p,q)\in\TE$ and
    $X=(x_1,x_2)\in T\TE$, so $x_i\in E$. If $p=\pm q$, every term of $H_\Theta$ contains
    $\Theta(p,\pm p,\dots)=0$; otherwise $E=\Span\{p,q\}$ and $\Theta(p,q,x_i,\cdot)=0$.
    Hence $h_\Theta(X,\cdot)=0$ along $\TE$, which gives the orthogonality for $g_{s,\Theta}$.
    Moreover $(\nabla_\nu h_\Theta)(X,Y)=\nu(h_\Theta(X,Y))$ for arbitrary extensions of $X,Y$.
    For $X=(J_Ep,0)$, $Y=(0,J_Eq)$ and $\nu=(a,b)\in E^\perp\oplus E^\perp$ we obtain,
    using $J_Ea=J_Eb=0$,
    $$\begin{aligned}
      2\,\nu(h_\Theta(X,Y))&=\big(\langle a,q\rangle+\langle p,b\rangle\big)\Theta(p,q,J_Ep,J_Eq)\\
      &\quad+z\,\Theta(a,q,J_Ep,J_Eq)+z\,\Theta(p,b,J_Ep,J_Eq)=0,
    \end{aligned}$$
    since in each summand at least three entries of $\Theta$ lie in $E$, and $h_\Theta(X,X)$ and
    $h_\Theta(Y,Y)$ vanish identically. Now Proposition~\ref{prelim:prop:flatsurfaces}(2) applies.
\end{proof}

\begin{lemma}\label{torusremoving:lem:secondfund}
    Let $E\perp F$, $(p,q)\in\TEF$, $X=(J_Ep,0)$, $Y=(0,J_Fq)$ and $d=\frac1{1+s}$. Then
    $g_{s,\Theta}=\hat g_s$ at the points of $\TEF$, $\TEF$ is intrinsically flat for $g_{s,\Theta}$
    with normal spaces $E^\perp\oplus F^\perp$, and its second fundamental form is
    $$\II(X,X)=\II(Y,Y)=0,\qquad \II(X,Y)=-\frac{\Theta(E,F)}{2}\,(q,p).$$
    In particular $\TEF$ is totally geodesic if and only if $\Theta(E,F)=0$. Furthermore,
    $\sec_{g_{s,\Theta}}(T_{(p,q)}\TEF)=\Theta(E,F)^2/(2d^2)$.
\end{lemma}
\begin{proof}
    On $\TEF$ we have $z=0$, so $h_\Theta$ vanishes there. By the proof of
    Lemma~\ref{cheeger:lem:totallygeodesic}, $\TEF$ is the fixed point set of a group of isometries
    of $\hat g_s$ which has no nonzero fixed vectors in $E^\perp\oplus F^\perp$; hence $\TEF$ is
    totally geodesic for $\hat g_s$ with normal spaces $E^\perp\oplus F^\perp$, and flat with
    $\abs X^2=\abs Y^2=d$, $X\perp Y$ by Lemma~\ref{cheeger:lem:orthogonaltorimetric}.
    Proposition~\ref{prelim:prop:flatsurfaces}(2) and Lemma~\ref{torusremoving:lem:zgradient} give
    $g(\II(X,Y),\nu)=-(\nabla_\nu h_\Theta)(X,Y)=-dz(\nu)H_\Theta(X,Y)$, hence
    $\II(X,Y)=-H_\Theta(X,Y)(q,p)$, and similarly for $X,X$ and $Y,Y$. Finally
    $H_\Theta(X,X)=H_\Theta(Y,Y)=0$ and $H_\Theta(X,Y)=\frac12\Theta(E,F)$, and the Gauss equation
    gives $$R(X,Y,Y,X)=\abs{\II(X,Y)}^2=\frac14\Theta(E,F)^2\norm{(q,p)}^2=\frac12\Theta(E,F)^2,$$ while
    $\abs{X\wedge Y}^2=d^2$.
\end{proof}

\subsection{Step (2)}
The plane $T_{(p,q)}\TEF$ is a critical point of $\sec_{\hat g_s}$ with value $0$, and by
Lemma~\ref{torusremoving:lem:secondfund} it gets curvature $\Theta(E,F)^2/(2d^2)$ for
$g_{s,\Theta}$. To see that nearby planes do not become flat, we compute the curvature exactly
along one tilt.

\begin{proposition}\label{torusremoving:prop:tilt}
    Let $E\perp F$, $(p,q)\in\TEF$, $x=J_Ep$, $y=J_Fq$, $X=(x,0)$, $D=(y,0)$, $Y=(0,y)$,
    $a=\Theta(E,F)$ and
    $$d=\frac1{1+s},\qquad m=d^2,\qquad \kappa=d-\frac3{2(1+2s)}=\frac{s-1}{2(1+s)(1+2s)} .$$
    Then for $u\in\R$ and $X_u=X+uD$ we have
    $$R_{g_{s,\Theta}}(X_u,Y,Y,X_u)=\kappa u^2+\tfrac12(mu+a)^2,\qquad \abs{X_u\wedge Y}^2=d^2(1+u^2).$$
\end{proposition}
\begin{proof}
    Since $x,y\perp p,q$, we have $X=(p\wedge x)^\ast$, $D=(p\wedge y)^\ast$ and $Y=(q\wedge y)^\ast$
    with $p\wedge x,p\wedge y,q\wedge y\in\mathfrak m_{(p,q)}$, and $P(B)=SB+BS$ with
    $S=pp^T+qq^T$ gives $P(B)=B$ for these three elements. Hence $C_s$ acts on $X,D$ and $Y$ by
    $d=\frac1{1+s}$, so $X,D$ and $Y$ are pairwise orthogonal with squared length $d$, and their horizontal
    lifts have $M_N$-components $dX,dD,dY$. Since $z\circ\pi$ does not depend on the
    $\SO(N)$-component, the Hessian of $z$ for $\hat g_s$ on these vectors is $d^2$ times the
    Hessian for the product metric, which is $\langle u,v'\rangle+\langle u',v\rangle$ at $z=0$.
    Hence $\Hess z(X_u,Y)=mu$ and $\Hess z(X_u,X_u)=\Hess z(Y,Y)=0$.

    Near $(p,q)$ the set $S=\{z=0\}$ is a hypersurface with normal $Z=(q,p)$, $\abs Z^2=2$, and second
    fundamental form $\II^S=-\frac12\Hess z\,Z$ for $\hat g_s$. Let $L=\Span\{p,q,y\}$. The set
    $O=S\cap(S(L)\times S(L))$ is a fixed point component in $S$ of the isometry
    $(p',q')\mapsto(R_Lp',R_Lq')$, hence totally geodesic in $S$. It is a free orbit of the diagonal
    $\SO(L)$-action, and under $\SO(L)\cong\SO(3)$ the vector fields $D$, $Y$ and $(q,-p)$ along $O$
    correspond to left-invariant vector fields with cyclic brackets, with squared lengths $d$, $d$ and
    $\frac2{1+2s}$ by Proposition~\ref{cheeger:prop:commontorimetric}. For such a metric
    \cite[\S4]{Milnor76} gives $R^O(D,Y,Y,D)=d-\frac34\cdot\frac2{1+2s}=\kappa$. Moreover
    $R^{\hat g_s}(X,Y,Y,X)=0$ since $\TEF$ is flat and totally geodesic, and
    $R^{\hat g_s}(D,Y,Y,X)=0$ since $T_{(p,q)}\TEF$ is a critical point of $\sec_{\hat g_s}$. Since
    $\II^S(X,Y)=\II^S(Y,Y)=0$, the Gauss equation gives $R^S(X,Y,Y,X)=R^S(D,Y,Y,X)=0$, and hence
    $R^S(X_u,Y,Y,X_u)=u^2R^O(D,Y,Y,D)=\kappa u^2$.

    The tensor $h_\Theta$ vanishes at every point of $S$. Hence $S$ has the same induced metric and
    normal for $g_{s,\Theta}$, and by the formula in the proof of
    Proposition~\ref{prelim:prop:flatsurfaces}(2) its second fundamental form changes by
    $-H_\Theta\,Z$. Since $H_\Theta(X_u,X_u)=H_\Theta(Y,Y)=0$ and $H_\Theta(X_u,Y)=\frac a2$, it becomes
    $0$ on $X_u,X_u$ and $Y,Y$ and $-\frac12(mu+a)Z$ on $X_u,Y$. The Gauss equation gives
    $R_{g_{s,\Theta}}(X_u,Y,Y,X_u)=\kappa u^2+\frac14(mu+a)^2\abs Z^2$, and $\abs{X_u\wedge Y}^2=d^2(1+u^2)$ by
    orthogonality.
\end{proof}

For $s=1$ we have $\kappa=0$, and the tilt $u=-a/m$ produces a flat plane; this is why we take $s>1$.

\begin{theorem}\label{torusremoving:thm:zerocurvature}
    Let $N\ge4$ and $s>1$. There is $\delta>0$ such that for $\norm{\Theta}<\delta$ the metric
    $g_{s,\Theta}$ satisfies
    \begin{enumerate}
        \item $\sec_{g_{s,\Theta}}\ge0$.
        \item The set of zero curvature planes of $g_{s,\Theta}$ is exactly
        $$Z_\Theta=\ZI\cup\{\sigma\in\ZII\setvert\Theta(E,F)=0\}.$$
        \item Every common circle torus $\TE$ is flat and totally geodesic,
        $g_{s,\Theta}\vert_{\TE}=\hat g_s\vert_{\TE}$, and the splitting
        $T_{(p,q)}M_N=T\TE\oplus(E^\perp\oplus E^\perp)$ is orthogonal.
        \item Every orthogonal circle torus $\TEF$ with $\Theta(E,F)=0$ is flat and totally
        geodesic, and $g_{s,\Theta}=\hat g_s$ at its points.
        \item The normal Hessian of $\sec_{g_{s,\Theta}}$ along $\ZI$ is positive definite.
    \end{enumerate}
\end{theorem}
\begin{proof}
    (3) and (4) are Lemmas~\ref{torusremoving:lem:TE} and~\ref{torusremoving:lem:secondfund}. Choose an auxiliary Riemannian metric on $\GrM$ invariant under the
diagonal $\O(N)$-action and the antipodal maps on both factors, by
averaging over the compact group they generate. Use its normal
exponential disks along $\ZII$. By
    Theorem~\ref{cheeger:thm:hessian} and Lemma~\ref{cheeger:lem:Zsmooth},
    Lemma~\ref{prelim:lem:normalmin} applies to $\sec_{g_{s,\Theta}}$ along $\ZII$ with the parameter
    $\Theta$: there are $\rho,\delta_1>0$ such that for $\sigma\in\ZII$ and $\norm\Theta<\delta_1$ the
    function $\sec_{g_{s,\Theta}}$ has a unique minimum point on the normal disk of radius $\rho$ at
    $\sigma$, depending smoothly on $(\sigma,\Theta)$. Let $M(\sigma,\Theta)$ be the minimum value.
    If $\Theta(E,F)=0$, then $\sigma$ is a critical point of $\sec_{g_{s,\Theta}}$ with value $0$ by
    (4) and Proposition~\ref{prelim:prop:flatsurfaces}(1), so the minimum point is $\sigma$ and
    $M(\sigma,\Theta)=0$.

    Near a given $\sigma$ choose the orientations of $E,F$ continuously and let $\Omega_\sigma$ be the
    volume form of $E\oplus F$, extended by zero to $(E\oplus F)^\perp$, with $\Omega_\sigma(E,F)=1$.
    For $\Theta$ put $a=\Theta(E,F)$ and $\varphi(t)=M(\sigma,\Theta-a\Omega_\sigma+t\Omega_\sigma)$.
    Then $\varphi(0)=0$, and since the minimum point is $\sigma$ for $t=0$,
    Lemma~\ref{torusremoving:lem:secondfund} gives $\varphi'(0)=\partial_t\vert_{t=0}\frac{t^2}{2d^2}=0$.
    Taylor's formula gives
    $$M(\sigma,\Theta)=\varphi(a)=a^2\,r(\sigma,\Theta),\qquad r(\sigma,\Theta)=\int_0^1(1-v)\,\varphi''(va)\,dv,$$
    with $r$ continuous; it does not depend on the orientations, since reversing one replaces
    $\varphi(t)$ by $\varphi(-t)$.

    We compute $r(\sigma,0)=\frac12\partial_t^2\vert_{t=0}M(\sigma,t\Omega_\sigma)$. For
    $\alpha,\beta,\gamma\in\{\pm1\}$ let $R\in\O(N)$ act by $\alpha,\beta,\gamma,\gamma$ on
    $p,q,x=J_Ep,y=J_Fq$ and as the identity on $(E\oplus F)^\perp$. Then
    $R^\ast\Omega_\sigma=\alpha\beta\,\Omega_\sigma$, so by Lemma~\ref{torusremoving:lem:isometries}
    the maps $(p',q')\mapsto(\alpha Rp',\beta Rq')$ are isometries of $g_{s,t\Omega_\sigma}$ fixing
    $(p,q)$ and $\sigma$. They have no nonzero common fixed vector in $T_{(p,q)}M_N$, and their common
    fixed vectors in $T_\sigma\GrM$ are the variations of the basis $X,Y$ given by
    $x\mapsto x+uy$ and $y\mapsto y+vx$; those with $u+v=0$ are tangent to $\ZII$.
    Each of these sign maps preserves the normal disk at $\sigma$ and the
function $\sec_{g_{s,t\Omega_\sigma}}$, so it fixes the unique minimizer
on that disk. In their common fixed set, the two support planes are
orthogonal exactly when $\langle x+uy,y+vx\rangle=u+v=0$. Thus the
curve $u\mapsto\Span\{X+uD,Y\}$ is transverse to the fixed part of
$\ZII$. By Lemma~\ref{torusremoving:lem:secondfund}, the first
$t$-variation of $\sec_{g_{s,t\Omega_\sigma}}$ vanishes along $\ZII$.
Lemma~\ref{prelim:lem:normalmin}, applied in the common fixed set,
therefore gives $r(\sigma,0)$ as the quadratic coefficient of the
minimum along this curve.
    By
    Proposition~\ref{torusremoving:prop:tilt} the curvature of these planes for $g_{s,t\Omega_\sigma}$ is
    $\big(\kappa u^2+\frac12(mu+t)^2\big)/\big(d^2(1+u^2)\big)$, and Lemma~\ref{prelim:lem:normalmin} gives
    $$r(\sigma,0)=\frac1{2d^2}-\frac{m^2}{4d^2(\kappa+m^2/2)}=\frac{1}{2d^2}\,\frac{\kappa}{\kappa+m^2/2}>0,$$
    since $s>1$. As $\ZII$ is compact and $r$ is continuous, there are $c>0$ and $\delta_2\in(0,\delta_1)$
    with $r\ge c$ for $\norm\Theta<\delta_2$. Hence on the normal disks of radius $\rho$ around $\ZII$
    we have $\sec_{g_{s,\Theta}}\ge c\,\Theta(E,F)^2\ge0$, with equality only at the planes
    $\sigma\in\ZII$ with $\Theta(E,F)=0$, by the uniqueness of the minimum point.

    By Lemma~\ref{torusremoving:lem:TE} and Proposition~\ref{prelim:prop:flatsurfaces}(1), every
    $\sigma\in\ZI$ is a critical point of $\sec_{g_{s,\Theta}}$ with value $0$. Since the normal
    Hessian of $\sec_{\hat g_s}$ is positive definite along the compact set $\ZI$, it stays uniformly
    positive definite on a tubular neighbourhood of $\ZI$ for small $\Theta$; this gives (5), and by
    Taylor's formula $\sec_{g_{s,\Theta}}\ge0$ on this neighbourhood with equality exactly on $\ZI$.
    On the complement of the two neighbourhoods $\sec_{\hat g_s}$ has a positive minimum by
    Theorem~\ref{cheeger:thm:hessian}, hence so has $\sec_{g_{s,\Theta}}$ for small $\Theta$. This
    proves (1) and (2).
\end{proof}
\subsection{Step (3)}
In this step we fix the $4$-form $\Omega$. For $N=4$ let $\Omega=\vol$ be the volume form
of $\R^4$. For $N=7$ identify $\R^7=\mathrm{Im}\,\mathbb O$, let
$\varphi(x,y,z)=\langle x\cdot y,z\rangle$ be the associative $3$-form and let
$\Omega=\psi={*}\varphi$ be the coassociative $4$-form. For $N=8$ identify $\R^8=\mathbb O$,
let $e_1,\dots,e_7$ be an orthonormal basis of $\mathrm{Im}\,\mathbb O$, let $J_i$ denote left
multiplication by $e_i$ and let $\Omega$ be the Cayley form
$$\Omega(x,y,u,v)=\sum_{i=1}^7\langle J_ix,y\rangle\langle J_iu,v\rangle
-\langle x,u\rangle\langle y,v\rangle+\langle x,v\rangle\langle y,u\rangle .$$
Let $H=\SO(4)$, $G_2$ resp.\ $\Spin(7)$ act on $\R^N$ in the standard way.

\begin{proposition}\label{fourform:prop:choice}
    \begin{enumerate}
        \item For $N=4$ we have $\abs{\Omega(E,F)}=1$ for all orthogonal $2$-planes $E,F$.
        \item $\Omega$ is $H$-invariant.
    \end{enumerate}
\end{proposition}
\begin{proof}
    (1) $p,J_Ep,q,J_Fq$ is an orthonormal basis of $\R^4$, hence
    $\vol(p,q,J_Ep,J_Fq)=\pm1$. (2) is standard: $G_2$ is the automorphism group of
    $\mathbb O$ and therefore preserves $\varphi$, the metric and the orientation, hence
    $\psi$; and $\Spin(7)$ is the stabilizer of the Cayley form, see
    \cite{HarveyLawson82,Bryant87}.
\end{proof}
For $s>1$ and $\epsilon\in\R$ we put $\hat g_{s,\epsilon}=g_{s,\epsilon\Omega}$. By
Proposition~\ref{fourform:prop:choice}(2) and Lemma~\ref{torusremoving:lem:isometries}
with $\alpha=\beta=1$, the group $H$ acts isometrically on $\hat g_{s,\epsilon}$.

\begin{cor}\label{fourform:cor:N4}
    Let $N=4$, $\Omega=\vol$, $s>1$, and let $\delta$ be as in
    Theorem~\ref{torusremoving:thm:zerocurvature}. For $0<\abs\epsilon\cdot\norm\Omega<\delta$ the metric
    $\hat g_{s,\epsilon}$ has nonnegative sectional curvature, and its zero curvature planes are
    exactly $\ZI$.
\end{cor}
\begin{proof}
    By Proposition~\ref{fourform:prop:choice}(1), $\epsilon\Omega(E,F)\ne0$ for all $E\perp F$,
    hence $Z_{\epsilon\Omega}=\ZI$.
\end{proof}
\subsection{Step (4)}
Let $N\in\{7,8\}$ and let $H$ and $\Omega$ be as in Step (3). Then $H$ acts isometrically
on $(M_N,\hat g_{s,\epsilon})$. We apply the Cheeger deformation of
Section~\ref{cheeger:subsec:cheeger} to $g=\hat g_{s,\epsilon}$ and $G=H$ with the bi-invariant
metric $Q\vert_{\mathfrak h}$ and parameter $\tau>0$, and denote the result by
$\hat g_{s,\epsilon,\tau}$. Here $P$, $\mathfrak m_p$, $U$ and $V$ are as in
Section~\ref{cheeger:subsec:cheeger}, now with respect to $H$ and $\hat g_{s,\epsilon}$. By
\eqref{cheeger:eq:curvature}, $\hat g_{s,\epsilon,\tau}$ has nonnegative sectional curvature,
and, with $\D_\tau(\sigma)=C_\tau^{-1}\sigma$ as in the proof of Theorem~\ref{cheeger:thm:hessian},
$\D_\tau(\sigma)$ is flat for $\hat g_{s,\epsilon,\tau}$ if and only if $\sigma$ is flat
for $\hat g_{s,\epsilon}$, $[PU,PV]=0$ and $A_{\tilde X}\tilde Y=0$.

\begin{lemma}\label{exceptional:lem:orbittensor}
    Let $\pi_{\mathfrak h}$ denote the $Q$-orthogonal projection onto $\mathfrak h$.
    \begin{enumerate}
        \item Let $\sigma=T_{(p,q)}\TEF\in\ZII$, $X=(J_Ep,0)=X^h+U^\ast$ and
        $Y=(0,J_Fq)=Y^h+V^\ast$. Then
        $$PU=\frac{1}{1+s}\,\pi_{\mathfrak h}(J_E),\qquad
          PV=\frac{1}{1+s}\,\pi_{\mathfrak h}(J_F).$$
        \item Let $\sigma=T_{(p,q)}\TE\in\ZI$. Then $PU,PV\in\R\,\pi_{\mathfrak h}(J_E)$.
    \end{enumerate}
\end{lemma}
\begin{proof}
    Since $X^h$ is orthogonal to the orbit and $Z^\ast(p,q)=0$ for
    $Z\in\mathfrak k_{(p,q)}$, we have
    \begin{equation*}
        Q(PU,Z)=\hat g_{s,\epsilon}(X,Z^\ast)\qquad\text{for all } Z\in\mathfrak h. \tag{$\ast$}
    \end{equation*}
    (1) At points of $\TEF$ we have $\hat g_{s,\epsilon}=\hat g_s$. By
    Lemma~\ref{torusremoving:lem:secondfund} the splitting
    $T_{(p,q)}M_N=T\TEF\oplus(E^\perp\oplus F^\perp)$ is orthogonal, $X\perp Y$ and
    $\norm{X}^2=\frac1{1+s}$. The $T\TEF$-component of $Z^\ast=(Zp,Zq)$ is
    $\langle Zp,J_Ep\rangle X+\langle Zq,J_Fq\rangle Y$, and
    $\langle Zp,J_Ep\rangle=Q(J_E,Z)$. Hence $(\ast)$ gives
    $Q(PU,Z)=\frac1{1+s}Q(J_E,Z)$ for all $Z\in\mathfrak h$; similarly for $PV$.

    (2) On $\TE$ the splitting $T\TE\oplus(E^\perp\oplus E^\perp)$ is orthogonal by
    Lemma~\ref{torusremoving:lem:TE}. Since $p,q\in S(E)$, the $T\TE$-component of $Z^\ast$ is
    $Q(J_E,Z)\,(J_Ep,J_Eq)$, and $(\ast)$ gives
    $PU=\hat g_{s,\epsilon}\big(X,(J_Ep,J_Eq)\big)\,\pi_{\mathfrak h}(J_E)$; similarly for $V$.
\end{proof}
\begin{lemma}\label{exceptional:lem:complementary}
    Let $N\in\{7,8\}$, let $H$ and $\Omega$ be as in Step (3), and let $E\perp F$ be
    oriented $2$-planes. If $[\pi_{\mathfrak h}(J_E),\pi_{\mathfrak h}(J_F)]=0$, then
    $\abs{\Omega(E,F)}=1$.
\end{lemma}
\begin{proof}
    Choose $x\in S(E)$ and $u\in S(F)$. By the standard decomposition of
    $\Lambda^2\R^N\cong\so(N)$ under $H$ \cite{Bryant05,Karigiannis08}, the $Q$-orthogonal
    complement of $\mathfrak h$ consists of the maps $v\mapsto w\times v$, $w\in\R^7$, resp.\
    of the left multiplications $J_c$, $c\in\mathrm{Im}\,\mathbb O$, and
    $$\pi_{\mathfrak h}(J_E)=J_E-\tfrac13\,(v\mapsto e\times v)\quad\text{resp.}\quad
      \pi_{\mathfrak h}(J_E)=J_E-\tfrac14J_c,$$
    where $e=x\times J_Ex$ resp.\ $c=\sum_i\langle J_ix,J_Ex\rangle e_i$, so that $\abs{c}=1$
    and $J_cx=J_Ex$. In particular $\pi_{\mathfrak h}(J_E)$ equals $\frac23J_E$ resp.\
    $\frac34J_E$ on $E$; on $E^\perp$ it vanishes on $\R e$ and equals
    $-\frac13(v\mapsto e\times v)$, a complex structure up to the factor, on
    $W=(E\oplus\R e)^\perp$ for $N=7$, and equals $-\frac14J_c$ for $N=8$.

    The same holds for $F$. Hence $\pi_{\mathfrak h}(J_F)^2$ has the eigenvalue $-\frac49$
    resp.\ $-\frac9{16}$ exactly on $F$. If $\pi_{\mathfrak h}(J_E)$ commutes with
    $\pi_{\mathfrak h}(J_F)$, it preserves $F\subset E^\perp$, and its restriction to $F$ is
    either zero or invertible. For $N=7$ it cannot be zero, since its kernel in $E^\perp$ is
    $\R e$; hence $F\subset W$ and $J_Fu=\pm\, e\times u$. For $N=8$ we get $J_Fu=\pm J_cu$.

    For $N=7$ the associative form $\varphi$ vanishes on $E\oplus F$: we have
    $\varphi(x,J_Ex,u)=\langle e,u\rangle=0$, $\varphi(x,J_Ex,e\times u)=0$, and, using
    $u\times(e\times u)=e$, also $\varphi(x,u,e\times u)=\langle x,e\rangle=0$ and
    $\varphi(J_Ex,u,e\times u)=0$. Hence $E\oplus F$ is coassociative and $\abs{\psi}=1$ on an
    orthonormal basis of it \cite{HarveyLawson82}. For $N=8$ put
    $d_i=\langle J_iu,J_Fu\rangle=\pm c_i$. By the formula for the Cayley form and $E\perp F$,
    $\Omega(x,J_Ex,u,J_Fu)=\sum_ic_id_i=\pm1$. Since
    $\Omega(E,F)=-\Omega(x,J_Ex,u,J_Fu)$, the claim follows.
\end{proof}
\begin{theorem}\label{exceptional:thm:step2}
    Let $N\in\{7,8\}$ and $s>1$, let $\delta$ be as in Theorem~\ref{torusremoving:thm:zerocurvature}
    and $\Omega,H$ as in Step (3). For $0<\abs{\epsilon}\cdot\norm{\Omega}<\delta$ and $\tau>0$ the metric
    $\hat g_{s,\epsilon,\tau}$ satisfies
    \begin{enumerate}
        \item $\sec_{\hat g_{s,\epsilon,\tau}}\ge0$.
        \item The zero curvature planes are exactly $\ZI$.
        \item Every common circle torus $\TE$ is flat and totally geodesic.
        \item The normal Hessian of $\sec_{\hat g_{s,\epsilon,\tau}}$ along $\ZI$ is positive
        definite.
        \item The splitting $T_{(p,q)}M_N=T\TE\oplus(E^\perp\oplus E^\perp)$ is orthogonal for
        $\hat g_{s,\epsilon,\tau}$, and $\hat g_{s,\epsilon,\tau}\vert_{\TE}=\hat g_{s+\ell\tau}\vert_{\TE}$
        with $\ell=\frac23$ for $N=7$ and $\ell=\frac34$ for $N=8$.
    \end{enumerate}
\end{theorem}
\begin{proof}
    Let $(p,q)\in\TE$ and $K=\pi_{\mathfrak h}(J_E)$. By the proof of
    Lemma~\ref{exceptional:lem:complementary}, $K$ acts on $E$ as $\ell J_E$ with
    $\ell=\frac23$ resp.\ $\frac34$, hence $K^\ast(p,q)=\ell(J_Ep,J_Eq)\in T\TE$.
    Moreover $K\in\mathfrak m_{(p,q)}$, since $Q(K,Z)=\langle Zp,J_Ep\rangle=0$ for
    $Z\in\mathfrak k_{(p,q)}$, and the computation in the proof of
    Lemma~\ref{exceptional:lem:orbittensor}(2) gives $PK=\ell\norm{(J_Ep,J_Eq)}^2K$ and
    shows that every $Y_0\in T\TE$ orthogonal to $K^\ast$ is horizontal. Hence
    $T\TE=\R Y_0\oplus\R K^\ast$ splits into a horizontal and a vertical line, $C_\tau$
    preserves $T\TE$, and $\D_\tau$ maps $\ZI$ onto itself.

    By this splitting, the horizontal lifts of vectors tangent to $\TE$ are tangent to
    $\TE\times\exp(\R K)\subset M_N\times H$. This submanifold is totally geodesic for
    $\hat g_{s,\epsilon}\oplus\tau^{-1}Q$ by Lemma~\ref{torusremoving:lem:TE}, since
    $\exp(\R K)$ is a geodesic of the bi-invariant metric. In the angular coordinates
    $(\alpha,\beta,\theta)$ its metric has constant coefficients and the projection is
    the linear map $(\alpha,\beta,\theta)\mapsto(\alpha-\ell\theta,\beta-\ell\theta)$.
    Hence horizontal
    geodesics stay in it and the horizontal distribution there is integrable, so $\TE$ is
    totally geodesic and flat for $\hat g_{s,\epsilon,\tau}$. This proves (3).

    By \eqref{cheeger:eq:curvature} and Theorem~\ref{torusremoving:thm:zerocurvature}, every
    zero plane of $\hat g_{s,\epsilon,\tau}$ is of the form $\D_\tau(\sigma)$ with
    $\sigma\in\ZI$, or $\sigma\in\ZII$ with $\Omega(E,F)=0$, and $[PU,PV]=0$. For
    $\sigma\in\ZII$, Lemma~\ref{exceptional:lem:orbittensor}(1) gives
    $[PU,PV]=\frac1{(1+s)^2}[\pi_{\mathfrak h}(J_E),\pi_{\mathfrak h}(J_F)]$, which is
    nonzero by Lemma~\ref{exceptional:lem:complementary}. Hence the zero set is contained in
    $\D_\tau(\ZI)=\ZI$, and conversely $\ZI$ consists of zero planes by (3). This proves
    (1) and (2).

    Finally, by \eqref{cheeger:eq:curvature},
    $\sec_{\hat g_{s,\epsilon,\tau}}\circ\D_\tau\ge\rho\,\sec_{\hat g_{s,\epsilon}}$ for a
    smooth positive function $\rho$. Both sides vanish to second order along $\ZI$, and
    $\D_\tau$ preserves $\ZI$. Hence the positive normal Hessian of
    Theorem~\ref{torusremoving:thm:zerocurvature}(5) yields (4).

    For (5) let $K=\pi_{\mathfrak h}(J_E)$; on $\TE$ we have
    $K^\ast=\ell(\partial_\alpha+\partial_\beta)$ and $\norm{K}_Q^2=\ell$ by the proof of
    Lemma~\ref{exceptional:lem:complementary}. If $A\in\mathfrak h$ is $Q$-orthogonal to $K$,
    then $A^\ast$ is normal to $\TE$, since its $T\TE$-component is
    $Q(J_E,A)(J_Ep,J_Eq)=0$. Hence for $V\in T\TE$ the minimum defining
    $\hat g_{s,\epsilon,\tau}(V,V)$ is attained in $\R K$, and the $M_N$-component of the
    horizontal lift of $V$ is tangent to $\TE$; in particular the splitting stays orthogonal.
        Put $D_\pm=\partial_\alpha\pm\partial_\beta$. By
    Proposition~\ref{cheeger:prop:commontorimetric}, these directions
    are orthogonal for $\hat g_{s,\epsilon}|_{\TE}=\hat g_s|_{\TE}$,
    with squared lengths $2/(1+2s)$ and $2$, respectively.
    Since $K^\ast=\ell D_+$ and $PK=\ell\norm{D_+}^2K$, the
    Cheeger tensor $C_\tau$ multiplies $D_+$ by
    $(1+2\ell\tau/(1+2s))^{-1}$ and fixes the horizontal vector
    $D_-$. Their new squared lengths are therefore
    $2/(1+2(s+\ell\tau))$ and $2$, and they remain orthogonal.
    This proves $\hat g_{s,\epsilon,\tau}|_{\TE}
    =\hat g_{s+\ell\tau}|_{\TE}$.
\end{proof}
\section{Step 3: Removing the common circle tori}\label{sec:step3}
In this section we remove the remaining zero planes $\ZI$. Following \cite{BH}, we normalize
$g_0=\frac12\hat g_1$. By Proposition~\ref{cheeger:prop:commontorimetric}, $g_0$ induces on
every $\TE$ the metric
$$G=\tfrac13\,d\alpha^2-\tfrac13\,d\alpha\, d\beta+\tfrac13\,d\beta^2
   =\tfrac1{12}(d\alpha+d\beta)^2+\tfrac14(d\alpha-d\beta)^2 .$$
We call a metric $g$ on $M_N$ an \emph{admissible background} if
\begin{enumerate}
    \item[(B1)] $\sec_g\ge0$ and the zero curvature planes of $g$ are exactly $\ZI$;
    \item[(B2)] every $\TE$ is totally geodesic, the splitting
    $T_{(p,q)}M_N=T\TE\oplus(E^\perp\oplus E^\perp)$ is $g$-orthogonal, and there are constants
    $a_\pm>0$ with $a_+a_-=\frac1{12}$ such that $g\vert_{\TE}=G_g$ for every $E$, where
    $$G_g=\tfrac12\big(a_+(d\alpha+d\beta)^2+a_-(d\alpha-d\beta)^2\big);$$
    \item[(B3)] the normal Hessian of $\sec_g$ along $\ZI$ is positive definite.
\end{enumerate}
For $g_0$ we have $G_{g_0}=G$, $a_+=\frac16$ and $a_-=\frac12$.

\begin{proposition}\label{commontori:prop:background}
    For $N\in\{3,4,7,8\}$ there are admissible backgrounds arbitrarily $C^\infty$-close to $g_0$.
\end{proposition}
\begin{proof}
    For $N=3$ take $g=g_0$; then $\ZII=\emptyset$ and the claims follow from
    Theorem~\ref{cheeger:thm:hessian}, Lemma~\ref{cheeger:lem:totallygeodesic} and
    Lemma~\ref{torusremoving:lem:TE}. For $N=4,7,8$ choose $s_j>1$ with $s_j\to1$ and $\epsilon_j\ne0$
    with $\epsilon_j\to0$ and $\abs{\epsilon_j}\cdot\norm\Omega$ smaller than the constant $\delta$ of
    Theorem~\ref{torusremoving:thm:zerocurvature} for $s=s_j$. For $N=4$ put
    $\bar g_j=\frac12\hat g_{s_j,\epsilon_j}$ and $\xi_j=s_j$; for $N=7,8$ choose also $\tau_j\to0$ and put
    $\bar g_j=\frac12\hat g_{s_j,\epsilon_j,\tau_j}$ and $\xi_j=s_j+\ell\tau_j$. By
    Theorem~\ref{torusremoving:thm:zerocurvature}, Corollary~\ref{fourform:cor:N4} and
    Theorem~\ref{exceptional:thm:step2}, $\bar g_j$ satisfies (B1), (B3) and (B2) except for the
    angular metric, which by Proposition~\ref{cheeger:prop:commontorimetric} is
    $$\tfrac12\hat g_{\xi}\vert_{\TE}=\frac1{4(1+2\xi)}(d\alpha+d\beta)^2+\frac14(d\alpha-d\beta)^2,
      \qquad \xi=\xi_j,$$
    with $a_+a_-=\frac1{4(1+2\xi)}$. Hence $g_j=c_{\xi_j}\bar g_j$ with $c_\xi=\sqrt{(1+2\xi)/3}$ satisfies
    (B2), since rescaling by a constant multiplies $a_+a_-$ by $c_\xi^2$. Constant rescaling preserves
    total geodesy, orthogonality and the zero planes and multiplies the sectional curvature and its
    normal Hessian by $c_\xi^{-1}$, so $g_j$ is an admissible background. As $j\to\infty$ we have
    $\bar g_j\to g_0$ in $C^\infty$ and $c_{\xi_j}\to1$.
\end{proof}
Let $g$ be an admissible background and let $g_t=g+t\,h_1+t^2h_2+t^3h_3+O(t^4)$ be a
smooth family of metrics. For $\sigma=\Span\{\xi,\eta\}\in\Gr_2(M_N)$ put
$$u(\sigma,t)=\frac{R_{g_t}(\xi,\eta,\eta,\xi)}{\abs{\xi}_g^2\abs{\eta}_g^2-g(\xi,\eta)^2},$$
which is independent of the basis and has the sign of $\sec_{g_t}(\sigma)$; we have $u(\cdot,0)=\sec_g$.
By Lemma~\ref{cheeger:lem:Zsmooth}, (B1) and (B3), Lemma~\ref{prelim:lem:normalmin} applies to $u$ in
tubular coordinates $(\sigma,w)$ around $\ZI$, and we use its notation $H$, $\bar w$, $q$ and $b$.

\begin{proposition}\label{commontori:prop:framework}
    Let $g$ be an admissible background and assume $u^{(1)}=0$ on $\ZI$. If $q\ge0$ on $\ZI$ and
    $b>0$ on $\{q=0\}$, then $g_t$ has positive sectional curvature for all sufficiently small $t>0$.
\end{proposition}
\begin{proof}
    Let $r$ be as in Lemma~\ref{prelim:lem:normalmin} and $U$ the image of $\{\norm w<r\}$. Since
    $\{q=0\}$ is compact and $b$ is continuous, there are a neighbourhood $V$ of $\{q=0\}$ in $\ZI$
    and $c>0$ with $b\ge c$ on $V$ and $q\ge c$ on $\ZI\setminus V$. By
    Lemma~\ref{prelim:lem:normalmin}, $u\ge t^2q+t^3b-Ct^4$ on $U$, which is positive for small $t>0$
    on both parts. On the compact set $\Gr_2(M_N)\setminus U$, $\sec_g$ has a positive minimum by
    (B1), so $\sec_{g_t}>0$ there for small $t$; compare \cite[Theorem~2.12]{BH}.
\end{proof}
Let $(\alpha,\beta)$ be angular coordinates on $\TE$. For a symmetric $2$-tensor $k$ put
$$\mathscr Lk=\partial_\alpha\partial_\beta k_{\alpha\beta}
  -\tfrac12\big(\partial_\beta^2k_{\alpha\alpha}+\partial_\alpha^2k_{\beta\beta}\big),$$
where $k_{\alpha\beta}=k(\partial_\alpha,\partial_\beta)$, $k_{\alpha\alpha}$, $k_{\beta\beta}$ are
regarded as functions on $\TE$. Since
$\abs{\partial_\alpha}_g^2\abs{\partial_\beta}_g^2-g(\partial_\alpha,\partial_\beta)^2=\det G_g=a_+a_-=\frac1{12}$
on $\TE$, Proposition~\ref{prelim:prop:flatsurfaces}(3) gives for
$g_t=g+th_1+t^2h_2+O(t^3)$ on $\ZI$
$$u^{(1)}=12\,\mathscr Lh_1,\qquad q=\mathscr Q_g(h_1,h_1)+12\,\mathscr Lh_2 .$$
Here, for a symmetric $2$-tensor $h$, we denote by $u_h^{(j)}$ the Taylor coefficients of $u$ for the
family $g+th$ in fixed tubular coordinates and put
$$\mathscr Q_g(h,h)=u_h^{(2)}-\tfrac12\,\partial_wu_h^{(1)}\big[H^{-1}\partial_wu_h^{(1)}\big]$$
at $(\sigma,0)$, and $\mathscr Q_g(h,h')$ denotes its polarization. If $u_h^{(1)}=0$ on $\ZI$, then
$\mathscr Q_g(h,h)$ is the coefficient $q$ of the family $g+th$. In particular $u^{(1)}=0$ on $\ZI$ if
$h_1\vert_{T\TE}$ has constant coefficients on every $\TE$.

The definitions of $q$, $b$ and $\mathscr Q_g$ only use (B2) and (B3); by
Theorem~\ref{cheeger:thm:hessian}, Lemma~\ref{cheeger:lem:totallygeodesic},
Proposition~\ref{cheeger:prop:commontorimetric} and Lemma~\ref{torusremoving:lem:TE}, they
also apply to $g_0$ for every $N$. Let $u^{(1)}=0$ on $\ZI$. If $g_t$ is replaced by $\phi_t^\ast g_t$,
where $\phi_t$ are diffeomorphisms between neighbourhoods of the base point of $\sigma$, depending
smoothly on $t$, with $\phi_0=\Id$, then $u(\cdot,t)$ is replaced by $\rho_t\cdot u(d\phi_t(\cdot),t)$ with
$\rho_0=1$. Hence, by Lemma~\ref{prelim:lem:normalmin}, $q(\sigma)$ does not change, and neither does
$b(\sigma)$ if $q=dq=0$ at $\sigma$. In particular
$\mathscr Q_g(\Phi^\ast h,\Phi^\ast h)=\mathscr Q_g(h,h)\circ d\Phi$ for every isometry $\Phi$ of $g$
preserving $\ZI$ and every $h$ with $\mathscr Lh=0$ on $\ZI$.

\begin{lemma}\label{commontori:lem:gzero}
    For $(p,q)\in M_N$ and $W=(u,v)\in T_{(p,q)}M_N$ we have
    $$g_0(W,W)=\frac{\abs u^2+\abs v^2-z\langle u,v\rangle
      +\frac13\big(\langle u,q\rangle^2+\langle v,p\rangle^2+4\langle u,q\rangle\langle v,p\rangle\big)}{4-z^2}.$$
\end{lemma}
\begin{proof}
    Both sides are continuous and invariant under the diagonal $\O(N)$-action, so we may assume
    $p\ne\pm q$ and put $E=\Span\{p,q\}$. Both sides make $T_{(p,q)}\TE$ and $E^\perp\oplus E^\perp$
    orthogonal (Lemma~\ref{torusremoving:lem:TE}), agree on $T_{(p,q)}\TE$
    (Proposition~\ref{cheeger:prop:commontorimetric}) and are invariant under $\O(E^\perp)$. Hence
    it suffices to consider $W=(\alpha y,\beta y)$ for a unit vector $y\in E^\perp$. Choose $x\in E$
    with $\langle x,p\rangle=\alpha$, $\langle x,q\rangle=\beta$ and put
    $B=yx^T-xy^T\in\mathfrak m_{(p,q)}$. Then $B^\ast=W$ and $PB=y(Sx)^T-(Sx)y^T$ with
    $S=pp^T+qq^T$, so Proposition~\ref{cheeger:prop:tensors} gives
    $$2g_0(W,W)=Q\big(P(1+P)^{-1}B,B\big)=\langle S(1+S)^{-1}x,x\rangle .$$
    Since $p\pm q$ are eigenvectors of $S\vert_E$ with eigenvalues $1\pm z$, this equals
    $2(\alpha^2+\beta^2-z\alpha\beta)/(4-z^2)$.
\end{proof}

For $a\in\R^N$ and $W=(u,v)\in T_{(p,q)}M_N$ put
\begin{align*}
    \Xi^+_W&=p\wedge u+q\wedge v-\tfrac z2\,(q\wedge u+p\wedge v)
      +\tfrac13\big(\langle v,p\rangle-\langle u,q\rangle\big)\,p\wedge q,\\
    \Xi^-_W&=p\wedge u-q\wedge v+\tfrac z2\,(q\wedge u-p\wedge v)
      +\big(\langle u,q\rangle+\langle v,p\rangle\big)\,p\wedge q,
\end{align*}
and define a symmetric $2$-tensor $\mathscr A_a$ on $M_N$ by polarization of
\begin{equation}\label{commontori:eq:vectortensor}
    \mathscr A_a(W,W)=\frac{1}{4(4-z^2)}\left(
    \frac{\langle p\wedge q\wedge(v-u),\,a\wedge\Xi^+_W\rangle}{2-z}
    +\frac{\langle p\wedge q\wedge(u+v),\,a\wedge\Xi^-_W\rangle}{2+z}\right),
\end{equation}
where $\langle\cdot,\cdot\rangle$ denotes the Euclidean inner product on $\Lambda^3\R^N$.

\begin{remark}\label{commontori:rem:BH}
    Identify $\so(N)$ with $\Lambda^2\R^N$ via $\langle B,x\wedge y\rangle=\langle Bx,y\rangle$. By
    Lemma~\ref{commontori:lem:gzero} we have for $B\in\so(N)$
    $$g_0\big((Bp,Bq),W\big)=\frac{\langle B,\Xi^+_W\rangle}{4-z^2},\qquad
      g_0\big((Bp,-Bq),W\big)=\frac{\langle B,\Xi^-_W\rangle}{4-z^2},$$
    so $\Xi^\pm_W$ are dual to the action fields $B^\ast=(Bp,Bq)$ and to $(Bp,-Bq)$. Moreover
    $(p+q)\wedge\Xi^+_W=\frac{2+z}2\,p\wedge q\wedge(v-u)$ and
    $(q-p)\wedge\Xi^+_W=-\frac{2-z}2\,p\wedge q\wedge(u+v)$, hence
    $$\mathscr A_a(W,W)=\frac{\langle(p+q)\wedge\Xi^+_W,a\wedge\Xi^+_W\rangle
      -\langle(q-p)\wedge\Xi^+_W,a\wedge\Xi^-_W\rangle}{2(4-z^2)^2}.$$
    For $N=3$ put $K_x=(x\times p,x\times q)$ and $J_x=(x\times p,-x\times q)$ as in
    \cite[Section~3]{BH}. Since $\Lambda^3\R^3$ is one-dimensional, this gives
    $$\mathscr A_a=\tfrac12\big(K_{p+q}^\flat\odot K_a^\flat-K_{q-p}^\flat\odot J_a^\flat\big),$$
    where $\flat$ refers to $g_0$ and $\alpha\odot\beta=\frac12(\alpha\otimes\beta+\beta\otimes\alpha)$.
    This is the type of the tensor $h^{(1)}_a$ of \cite[Section~5]{BH}, with constant coefficients.
\end{remark}

\begin{lemma}\label{commontori:lem:vectortensor}
    $\mathscr A_a$ is smooth and linear in $a$. For $A\in\O(N)$ and $\Phi(p,q)=(Ap,Aq)$ we have
    $\Phi^\ast\mathscr A_a=\mathscr A_{A^{-1}a}$, and $\mathscr A_a$ is invariant under the
    interchange of the two factors. For every $E\in\Gr_2(\R^N)$ we have
    $\mathscr A_a\vert_{T\TE}=0$, and if $a\in E$, then along $\TE$
    $$\mathscr A_a(X,\cdot)=0\quad\text{and}\quad(\nabla_W\mathscr A_a)(X,Y)=0\qquad
      \text{for }X,Y\in T\TE,\ W\in TM_N,$$
    where $\nabla$ is the Levi-Civita connection of any metric.
\end{lemma}
\begin{proof}
    The denominators are positive since $\abs z\le1$. The equivariance holds since
    \eqref{commontori:eq:vectortensor} only involves inner and exterior products; the interchange
    maps $\Xi^\pm_W$ to $\pm\Xi^\pm_W$, $p\wedge q\wedge(v-u)$ to itself and $p\wedge q\wedge(u+v)$
    to its negative. For $W\in T_{(p,q)}\TE$ we have $u,v\in E$, so both $3$-vectors
    $p\wedge q\wedge(v-u)$ and $p\wedge q\wedge(u+v)$ vanish. Now let $a\in E$ and let $R_E\in\O(N)$
    be the reflection with $R_E\vert_E=\Id$ and $R_E\vert_{E^\perp}=-\Id$. The isometry
    $\Phi(p,q)=(R_Ep,R_Eq)$ of $g_0$ fixes $\TE$ pointwise, acts by $-1$ on $E^\perp\oplus E^\perp$
    and satisfies $\Phi^\ast\mathscr A_a=\mathscr A_a$. Hence $\mathscr A_a(X,\nu)=-\mathscr A_a(X,\nu)$
    and $(\nabla_\nu\mathscr A_a)(X,Y)=-(\nabla_\nu\mathscr A_a)(X,Y)$ for $\nu\in E^\perp\oplus E^\perp$
    and the Levi-Civita connection of $g_0$. Since $\mathscr A_a(X,\cdot)=0$ along $\TE$, we have
    $(\nabla_W\mathscr A_a)(X,Y)=W\big(\mathscr A_a(\tilde X,\tilde Y)\big)$ for arbitrary extensions
    $\tilde X,\tilde Y$, which does not depend on the connection.
\end{proof}

\begin{lemma}\label{commontori:lem:null}
    Let $g$ satisfy (B2) and (B3), let $E\in\Gr_2(\R^N)$, and let $h$ be a symmetric $2$-tensor
    such that along $\TE$ the restriction $h\vert_{T\TE}$ has constant coefficients in
    $(\alpha,\beta)$, and $h(X,\nu)=0$ and $(\nabla_\nu h)(X,Y)=0$ for $X,Y\in T\TE$ and
    $\nu\in E^\perp\oplus E^\perp$. Then $\mathscr Q_g(h,k)=0$ on $\hatTE$ for every symmetric
    $2$-tensor $k$. We call such tensors $h$ \emph{null along $\TE$}.
\end{lemma}
\begin{proof}
    By Proposition~\ref{prelim:prop:flatsurfaces}(2), applied to $g$ and $\frac s2h$, the torus $\TE$
    is totally geodesic for $g+sh$, and $g+sh$ induces on $\TE$ the metric $G_g+s\,h\vert_{T\TE}$, which
    has constant coefficients. By
    Proposition~\ref{prelim:prop:flatsurfaces}(1) every $\sigma\in\hatTE$ is a critical point of
    $\sec_{g+sh}$, hence of $u$ for the family $g+sh$, since $u$ is $\sec_{g+sh}$ times a positive
    function. Thus $\partial_wu^{(1)}=0$ at $\sigma$ for the family $g+th$, and by polarization
    $\mathscr Q_g(h,k)(\sigma)=\frac12\,\partial_s\partial_t\vert_{s=t=0}\,u(\sigma)$ for the family
    $g+sh+tk$. By Proposition~\ref{prelim:prop:flatsurfaces}(3), applied to $g+sh$, we have
    $\partial_t\vert_{t=0}u(\sigma)=12\,\mathscr Lk$, which does not depend on $s$.
\end{proof}

Put
$$f(z)=-\frac{(1-z)^2}{8(2-z)},\qquad \bar c(z)=\frac{11-z}{96(4+z)},\qquad C=\frac1{48}.$$
Then $\bar c$ is decreasing on $[-1,1]$, so $\bar c\ge\bar c(1)=C$ there. For $x\in\R^N$ let
$\mathscr T_x$ be the smooth symmetric $2$-tensor on $M_N$ with
$\mathscr T_x(W,W)=\abs{x\wedge\Xi^+_W}^2/(4-z^2)^2$. Let $E\in\Gr_2(\R^N)$ and let $x_\perp$ denote
the orthogonal projection of $x$ to $E^\perp$. For $W\in T\TE$ we have $\Xi^+_W\in\Lambda^2E=\R J_E$,
so Remark~\ref{commontori:rem:BH}, applied with $B=J_E$ and $B^\ast=\partial_\alpha+\partial_\beta$,
gives $\Xi^+_W=(4-z^2)\,G(\partial_\alpha+\partial_\beta,W)\,J_E=\frac{4-z^2}6\,(d\alpha+d\beta)(W)\,J_E$.
Hence
\begin{equation}\label{commontori:eq:restriction}
    \mathscr T_x\vert_{T\TE}=\frac{\abs{x_\perp}^2}{36}\,(d\alpha+d\beta)^2 .
\end{equation}

\begin{proposition}\label{commontori:prop:vector}
    Let $\Phi(p,q)=(p,-q)$. For all $a,b\in\R^N$ and $\sigma\in\hatTE\subset\ZI$ we have
    $$\mathscr Q_{g_0}(\mathscr A_a,\mathscr A_a)+18\,\mathscr L\big(f(z)\,\mathscr T_a\big)
      =\bar c(z)\,\abs{a_\perp}^2\qquad\text{and}\qquad
      \mathscr Q_{g_0}(\mathscr A_a,\Phi^\ast\mathscr A_b)=0.$$
\end{proposition}
\begin{proof}
    Write $a=a_E+a_\perp$ and $b=b_E+b_\perp$ with $a_E,b_E\in E$. By
    Lemma~\ref{commontori:lem:vectortensor}, $\mathscr A_{a_E}$ satisfies the hypotheses of
    Lemma~\ref{commontori:lem:null} along $\TE$, and so does $\Phi^\ast\mathscr A_{b_E}$, since
    $\Phi$ is an isometry of $g_0$ mapping $\TE$ onto itself
    (Lemma~\ref{torusremoving:lem:isometries}). Together with \eqref{commontori:eq:restriction},
    both expressions depend only on $a_\perp$ and $b_\perp$. For $A\in\O(N)$ the map
    $(p,q)\mapsto(Ap,Aq)$ is an isometry of $g_0$ commuting with $\Phi$ which pulls $\mathscr T_a$
    back to $\mathscr T_{A^{-1}a}$, so both expressions are invariant under
    $(\sigma,a,b)\mapsto(A\sigma,Aa,Ab)$. Taking $A\in\O(E^\perp)$, they are multiples of
    $\abs{a_\perp}^2$ and $\langle a_\perp,b_\perp\rangle$, and since $\O(N)$ acts transitively on
    $\{\sigma\in\ZI\setvert z=z_0\}$, the factors depend only on $z$.

    The interchange $\tau(p,q)=(q,p)$ is an isometry of $g_0$ which maps $\hatTE$ to itself and
    preserves $z$. It fixes $\mathscr A_a$, and since $\Phi\circ\tau(p,q)=(q,-p)=\tau(-p,q)$,
    Lemma~\ref{commontori:lem:vectortensor} with $A=-\Id$ gives
    $\tau^\ast\Phi^\ast\mathscr A_b=\Phi^\ast\mathscr A_{-b}=-\Phi^\ast\mathscr A_b$. Hence the
    factor of $\langle a_\perp,b_\perp\rangle$ equals its negative and vanishes.

    It remains to determine the factor of $\abs{a_\perp}^2$ for $\abs z<1$; the case $z=\pm1$
    follows by continuity. Let $a\perp E$ be a unit vector. Then this factor is the coefficient $q$
    of the family $g_0+t\mathscr A_a+\frac32t^2f(z)\mathscr T_a$, for which $u^{(1)}=0$ on $\ZI$ by
    Lemma~\ref{commontori:lem:vectortensor}. Let $L=E\oplus\R a$, $R_L\in\O(N)$ the reflection in
    $L$ and $M_L=S(L)\times S(L)$. Since $\ZI$ is locally a graph over $M_N$ near $\sigma$, we may
    compute $q$ on the slice $\Gr_2(T_{(p,q)}M_N)$. The isometry $(p,q)\mapsto(R_Lp,R_Lq)$ of this
    family fixes $\sigma$, so $\partial_wu^{(1)}$ vanishes on the $(-1)$-eigenspace of its
    differential and $H$ preserves the eigenspaces. Hence $\bar w$ is tangent to
    $\Gr_2(T_{(p,q)}M_L)$, and since $M_L$ is totally geodesic as a fixed point component, $q$
    coincides with the coefficient computed in $M_L$ by the Gauss equation. By
    Lemma~\ref{commontori:lem:gzero}, \eqref{commontori:eq:vectortensor} and the definition of
    $\mathscr T_a$, the restrictions of $g_0$, $\mathscr A_a$ and $\mathscr T_a$ to $M_L$ are given by
    the same formulas for $N=3$. Hence we may assume $N=3$.

    Let $N=3$ and $\abs z<1$. Replacing $a$ by $-a$ we may assume $\langle a,p\times q\rangle>0$, and
    we orient $E$ such that $J_Ex=a\times x$ for $x\in E$. Following \cite[Section~3]{BH}, write
    $z=\cos2\theta$ with $0<\theta<\frac\pi2$ and $q_1=\frac{p+q}{\abs{p+q}}$,
    $q_2=\frac{q-p}{\abs{q-p}}$, $q_3=q_1\times q_2$, so that $p=\cos\theta\,q_1-\sin\theta\,q_2$,
    $q=\cos\theta\,q_1+\sin\theta\,q_2$ and $q_3=a$. These formulas define $\theta$ and
    $q_1,q_2,q_3$ on $\{p\ne\pm q\}$ and identify it $\SO(3)$-equivariantly with
    $\SO(3)\times(0,\frac\pi2)$. Under this identification the vector fields
    $X_i=(q_i\times p,q_i\times q)$ are left invariant and
    $Y=\partial_\theta=(-q_3\times p,q_3\times q)$, so $[X_1,X_2]=X_3$ cyclically and $[Y,X_i]=0$.
    By Lemma~\ref{commontori:lem:gzero}, $g_0$ is diagonal in $(X_1,X_2,X_3,Y)$ with
    $$\abs{X_1}^2=\frac{\sin^2\theta}{2-z},\qquad\abs{X_2}^2=\frac{\cos^2\theta}{2+z},\qquad
      \abs{X_3}^2=\frac13,\qquad\abs Y^2=1 .$$
    Along $\TE$ the fields $X_3=\partial_\alpha+\partial_\beta$ and $Y$ are tangent and $X_1,X_2$
    are normal. At the points of $\TE$ near $(p,q)$ we have $q_3=a$, hence $K_{p+q}=2\cos\theta\,X_1$,
    $K_a=X_3$, $K_{q-p}=2\sin\theta\,X_2$ and $J_a=-Y$, and Remark~\ref{commontori:rem:BH} gives
    $$\mathscr A_a=\cos\theta\,X_1^\flat\odot X_3^\flat+\sin\theta\,X_2^\flat\odot Y^\flat .$$
    Let $R\in\O(3)$ be the reflection with $Rp=q$ and $Ra=a$. By
    Lemma~\ref{commontori:lem:vectortensor}, the isometry $\psi(x,y)=(Ry,Rx)$ of $g_0$ fixes
    $(p,q)$, $\mathscr A_a$ and $\mathscr T_a$, and $d\psi$ acts by $-1$ on $X_1,X_3$ and by $+1$ on
    $X_2,Y$.

    Let $W=\frac{\langle a,p\times q\rangle}{4(1+z)}\,(q\times p,q\times p)$. This is a smooth vector
    field on $\{p\ne-q\}$, invariant under $\psi$ and under rotations about $a$, and
    $W=\zeta\langle a,q_3\rangle X_2$ with $\zeta=\frac{\sin^2\theta}{2\cos\theta}$, where
    $X_3\langle a,q_3\rangle=Y\langle a,q_3\rangle=0$. Let $\phi_t$ be the local flow of $W$. By the
    discussion before Lemma~\ref{commontori:lem:gzero}, $q$ is also the coefficient of the family
    $$\phi_{-t}^\ast\big(g_0+t\mathscr A_a+\tfrac32t^2f(z)\mathscr T_a\big)
      =g_0+t\tilde h+t^2\tilde K+O(t^3),$$
    where $\tilde h=\mathscr A_a-\mathcal L_Wg_0$ and
    $\tilde K=\frac32f(z)\mathscr T_a-\mathcal L_W\mathscr A_a+\frac12\mathcal L_W^2g_0$; that is,
    $q=\mathscr Q_{g_0}(\tilde h,\tilde h)+12\,\mathscr L\tilde K$. Since
    $[W,X_3]=\zeta\langle a,q_3\rangle X_1$ and $[W,Y]=-\zeta'\langle a,q_3\rangle X_2$, where $'$
    denotes $\partial_\theta$, the tensor $\mathcal L_Wg_0$ vanishes on $TT_{E'}$ for every $E'$, and so
    does $\tilde h$ by Lemma~\ref{commontori:lem:vectortensor}. Moreover
    $(\mathcal L_Wg_0)(X_3,X_1)=\zeta\langle a,q_3\rangle(\frac13-\abs{X_1}^2)$,
    $(\mathcal L_Wg_0)(Y,X_2)=\zeta'\langle a,q_3\rangle\abs{X_2}^2$ and
    $(\mathcal L_Wg_0)(X_3,X_2)=(\mathcal L_Wg_0)(Y,X_1)=0$. Since
    $\zeta(\frac13-\abs{X_1}^2)=\frac{\cos\theta}6\abs{X_1}^2=\mathscr A_a(X_3,X_1)$, we get at the
    points of $\TE$ near $(p,q)$ that $\tilde h(X_3,X_1)=\tilde h(X_3,X_2)=\tilde h(Y,X_1)=0$ and
    $$\omega=\tilde h(Y,X_2)=\Big(\frac{\sin\theta}2-\zeta'\Big)\abs{X_2}^2=-\frac{\sin\theta}{2(2+z)} .$$
    Since $\mathscr A_a(X_3,X_3)=(\mathcal L_Wg_0)(X_3,X_3)=0$ everywhere, we get there
    $(\mathcal L_W\mathscr A_a)(X_3,X_3)=-2\zeta\mathscr A_a(X_1,X_3)$ and
    $(\mathcal L_W^2g_0)(X_3,X_3)=-2\zeta^2(\frac13-\abs{X_1}^2)$, so by
    \eqref{commontori:eq:restriction}
    $$\tilde K(X_3,X_3)=\frac{f(z)}6+\zeta\,\mathscr A_a(X_3,X_1)
      =-\frac{(1-z)^2}{48(2-z)}+\frac{\sin^4\theta}{12(2-z)}=0 .$$
    Rotations about $a$ preserve $g_0$, $\mathscr A_a$, $\mathscr T_a$ and $W$, and they act on $\TE$
    by translations in the direction $\partial_\alpha+\partial_\beta$. Hence the coefficients of
    $\tilde K\vert_{T\TE}$ depend only on $\delta=\beta-\alpha$, so
    $\mathscr L\tilde K=-\frac12\partial_\delta^2\tilde K(X_3,X_3)=0$ near $(p,q)$, and
    $q=\mathscr Q_{g_0}(\tilde h,\tilde h)$.

    As in \cite[Section~4]{BH} we use the slice of planes spanned by $X_3+w_1X_1+w_3X_2$ and
    $Y+w_4X_1+w_2X_2$, $w\in\R^4$, and expand the curvature numerator $k_{g_0+t\tilde h}$ of these
    planes as $k^{(0)}(w)+t\,k^{(1)}(w)+t^2k^{(2)}(w)+O(t^3)$. Since $\psi$ preserves $\tilde h$ and
    $d\psi$ acts by $w\mapsto(w_1,w_2,-w_3,-w_4)$ on the slice, $\partial_wk^{(1)}(0)$ vanishes in
    the directions $w_3,w_4$, and $\partial_w^2k^{(0)}(0)$ has no mixed terms between $(w_1,w_2)$ and
    $(w_3,w_4)$. Let $\mathbf H$ and $\mathbf r$ be the restrictions of $\partial_w^2k^{(0)}(0)$ and
    $\partial_wk^{(1)}(0)$ to the $(w_1,w_2)$-plane. Since $\abs{X_3\wedge Y}^2=\frac13$ and
    $k^{(0)}$, $dk^{(0)}$ and $k^{(1)}$ vanish at $w=0$, we get
    $$q=3\big(k^{(2)}(0)-\tfrac12\,\mathbf r^T\mathbf H^{-1}\mathbf r\big).$$

    Let $\dot\II$ be the first variation of the second fundamental form of $\TE$ for
    $g_0+t\tilde h$, with values in the normal bundle of $g_0$. Along $\TE$ we have
    $\nabla_{X_3}X_3=\nabla_{X_3}Y=\nabla_YY=0$, since $\TE$ is flat and totally geodesic. As
    $\tilde h$ vanishes on $TT_{E'}$ for all $E'$, Koszul's formula gives $\dot\II(X_3,X_3)=0$ and
    \begin{align*}
      g_0\big(\dot\II(X_3,Y),X_1\big)&=-\tfrac12\omega, & g_0\big(\dot\II(X_3,Y),X_2\big)&=0,\\
      g_0\big(\dot\II(Y,Y),X_1\big)&=0, & g_0\big(\dot\II(Y,Y),X_2\big)&=\omega';
    \end{align*}
    for instance $2g_0(\dot\II(X_3,Y),X_1)=-\tilde h([X_3,X_1],Y)=-\omega$. Since $g_0+t\tilde h$
    induces the flat metric $G$ on $\TE$, the Gauss equation gives
    $$k^{(2)}(0)=\abs{\dot\II(X_3,Y)}^2-g_0\big(\dot\II(X_3,X_3),\dot\II(Y,Y)\big)
      =\frac{\omega^2}{4\abs{X_1}^2}.$$

    Put $\gamma_i=\partial_\theta\log\abs{X_i}$ and
    $D=\frac12\big(\abs{X_1}^2+\abs{X_2}^2-\frac13\big)=\frac43\abs{X_1}^2\abs{X_2}^2$. Koszul's
    formula gives $\nabla_YX_i=\nabla_{X_i}Y=\gamma_iX_i$ and $\nabla_{X_i}X_i=-\gamma_i\abs{X_i}^2Y$
    for $i=1,2$, as well as
    \begin{align*}
      \nabla_{X_1}X_2&=3(\abs{X_2}^2-D)X_3, & \nabla_{X_2}X_1&=3(D-\abs{X_1}^2)X_3,\\
      \nabla_{X_3}X_1&=\frac D{\abs{X_2}^2}X_2, & \nabla_{X_3}X_2&=-\frac D{\abs{X_1}^2}X_1 .
    \end{align*}
    The Codazzi equation and $\II=O(t)$ give
    $$\mathbf r=2\begin{pmatrix}g_0\big((\nabla^\perp_{X_3}\dot\II)(Y,Y)-(\nabla^\perp_Y\dot\II)(X_3,Y),X_1\big)\\
      -g_0\big((\nabla^\perp_{X_3}\dot\II)(Y,X_3)-(\nabla^\perp_Y\dot\II)(X_3,X_3),X_2\big)\end{pmatrix}
      =\begin{pmatrix}\big(1-\frac{2D}{\abs{X_2}^2}\big)\omega'-\gamma_1\omega\\
      \frac D{\abs{X_1}^2}\,\omega\end{pmatrix}.$$
    For the curvature tensor $R$ of $g_0$, using $D'=\abs{X_1}^2\gamma_1+\abs{X_2}^2\gamma_2
    =2D(\gamma_1+\gamma_2)$ for the mixed entry, the entries of $\mathbf H=(H_{ij})$ are
    \begin{align*}
      \tfrac12H_{11}&=R(X_1,Y,Y,X_1)=-\abs{X_1}^2(\gamma_1'+\gamma_1^2),\\
      \tfrac12H_{12}=\tfrac12H_{21}&=R(X_1,X_2,Y,X_3)+R(X_1,Y,X_2,X_3)=\gamma_1(\abs{X_1}^2+D),\\
      \tfrac12H_{22}&=R(X_3,X_2,X_2,X_3)=\abs{X_2}^2-2D+\frac{D^2}{\abs{X_1}^2}.
    \end{align*}
    Now $\gamma_1=\frac{\cos\theta}{\sin\theta\,(2-z)}$ and
    $\gamma_1'+\gamma_1^2=-\frac{2z+5}{(2-z)^2}$, and with
    $\Pi=\diag\big(\frac{\sin\theta}{2-z},\frac{\cos\theta}{3(2+z)}\big)$ a direct substitution gives
    $$\mathbf r=\frac{2\omega\cos\theta}3\,\Pi\begin{pmatrix}1\\6\end{pmatrix},\qquad
      \mathbf H=\frac2{2-z}\,\Pi\mathbf M\Pi,\qquad
      \mathbf M=\begin{pmatrix}2z+5&5z+8\\5z+8&16+12z-z^2\end{pmatrix}.$$
    Since $\det\mathbf M=2(2-z)(1+z)(4+z)$, $(1,6)\operatorname{adj}(\mathbf M)(1,6)^T=100+24z-z^2$,
    $\cos^2\theta=\frac{1+z}2$ and $4\abs{X_1}^2=\frac{2(1-z)}{2-z}$, we obtain
    $$q=3\omega^2\Big(\frac{2-z}{2(1-z)}-\frac{100+24z-z^2}{36(4+z)}\Big)
      =\frac{\omega^2(2+z)^2(11-z)}{12(1-z)(4+z)}=\bar c(z),$$
    using $18(2-z)(4+z)-(1-z)(100+24z-z^2)=(2+z)^2(11-z)$ and
    $\omega^2=\frac{1-z}{8(2+z)^2}$.
\end{proof}

Now let $a,b\in\R^N$ be orthonormal, $E_0=\Span\{a,b\}$ and $\Sigma=T_{E_0}$, and put
$$\mathscr A=\mathscr A_a+\Phi^\ast\mathscr A_b,\qquad
  K=\tfrac32\big(f(z)\,\mathscr T_a+f(-z)\,\mathscr T_b\big),\qquad
  \varrho=\abs{a_\perp}^2+\abs{b_\perp}^2\ \text{ on }\ZI,$$
with $\Phi(p,q)=(p,-q)$ as in Proposition~\ref{commontori:prop:vector}. Here $\mathscr A$ and $K$ are smooth
tensors on $M_N$, and $\varrho$ is a smooth function on $\ZI$ which vanishes exactly on $\widehat\Sigma$.

\begin{proposition}\label{commontori:prop:opening}
    On $\ZI$ we have
    $$\mathscr Q_{g_0}(\mathscr A,\mathscr A)+12\,\mathscr LK=\bar c(z)\abs{a_\perp}^2+\bar c(-z)\abs{b_\perp}^2\ge C\varrho .$$
    Moreover, $\mathscr A$ and $K$ satisfy the hypotheses of Lemma~\ref{commontori:lem:null} along
    $\Sigma$; in particular, for every metric $g$ satisfying (B2), $\Sigma$ is totally geodesic for
    $g+t\mathscr A+t^2K$ and has the induced metric $G_g$.
\end{proposition}
\begin{proof}
    Let $\sigma\in\hatTE$. Since $\Xi^+$ is invariant under $\Phi$ and $z\circ\Phi=-z$, we have
    $K=\frac32f(z)\mathscr T_a+\Phi^\ast\big(\frac32f(z)\mathscr T_b\big)$. Since $\Phi$ is an isometry
    of $g_0$ which maps $\TE$ to itself by $(\alpha,\beta)\mapsto(\alpha,\beta+\pi)$, applying
    Proposition~\ref{commontori:prop:vector} at $\sigma$ and at $d\Phi(\sigma)$ proves the identity,
    and the inequality follows from $\bar c\ge C$ on $[-1,1]$. If $x\in E_0$, the map $W\mapsto x\wedge\Xi^+_W$ vanishes on
    $T\Sigma$; hence $\mathscr T_x(X,\cdot)=0$ along $\Sigma$, and
    $(\nabla_W\mathscr T_x)(X,Y)=W\big(\mathscr T_x(\tilde X,\tilde Y)\big)=0$ by the product rule.
    Together with Lemma~\ref{commontori:lem:vectortensor}, applied to $a,b\in E_0$, and since $\Phi$
    maps $\Sigma$ to itself, this proves the hypotheses of Lemma~\ref{commontori:lem:null}. The last
    claim follows from Proposition~\ref{prelim:prop:flatsurfaces}(2).
\end{proof}

For an admissible background $g$ we use the following tensors and metric family, with
$a,b,E_0,\Sigma,\mathscr A,K,\varrho$ as above. Choose a
unit vector $e\in E_0^\perp$, put $B_0=a\wedge b$ and $B_1=b\wedge e$ in $\so(N)\cong\Lambda^2\R^N$,
and consider the vector fields
$$U=(B_0p,B_0q),\qquad U^-=(B_0p,-B_0q),\qquad V=(B_1p,B_1q).$$
We orient $E_0$ such that $J_{E_0}=B_0\vert_{E_0}$; then $U=\partial_\alpha+\partial_\beta$ and
$U^-=\partial_\alpha-\partial_\beta$ along $\Sigma$, and $V$ is normal to $\Sigma$. For a metric $m$
and $v\in\R$ put
$$\mathscr S_v(m)=m+v\,V^{\flat_m}\odot(U^-)^{\flat_m}+\tfrac{v^2}4\,\abs V_m^2\,\big((U^-)^{\flat_m}\big)^2,$$
which is $m(\Lambda\,\cdot,\Lambda\,\cdot)$ for $\Lambda=\Id+\frac v2\,V\otimes(U^-)^{\flat_m}$, hence a metric
for sufficiently small $\abs v$. For constants $\lambda,\mu\ge0$ let $h=(U^\flat)^2$ and
$$g_t=\mathscr S_{t\mu}\big(g+t(\mathscr A+\lambda h)+t^2K\big),$$
where from now on $\flat$ refers to $g$ unless stated otherwise.

\begin{lemma}\label{commontori:lem:rotation}
    Let $m$ be a metric satisfying (B2), $B\in\so(N)$ and $E\in\Gr_2(\R^N)$.
    \begin{enumerate}
        \item For $j\ge1$ and every smooth function $f$, the tensor $f(\mathcal L_{B^\ast})^jm$ vanishes on
        $T\TE$ and is null along $\TE$.
        \item If $L$ is a symmetric $2$-tensor such that $L\vert_{TT_{E'}}$ has constant coefficients for every
        $E'$, then $(\mathcal L_{B^\ast})^jL$ has the same property for every $j\ge1$.
        \item Let $B,B'\in\so(N)$ preserve $E$. If $Z$ is one of $(Bp,Bq)$, $(Bp,-Bq)$, and $Z'$ is one of
        $(B'p,B'q)$, $(B'p,-B'q)$, then $Z^{\flat_m}\odot Z'^{\flat_m}$ is null along $\TE$.
    \end{enumerate}
\end{lemma}
\begin{proof}
    The flow $\varphi_s(p,q)=(e^{sB}p,e^{sB}q)$ maps $\TE$ onto $T_{e^{sB}E}$, preserving angular
    coordinates and normal spaces. By (B2), every $\varphi_s^\ast m$ therefore induces $G_m$ on $\TE$,
    keeps $T\TE\perp E^\perp\oplus E^\perp$ and keeps $\TE$ totally geodesic; in coordinates which are
    affine on $\TE$ the latter means $\partial_\nu m_{XY}=\partial_Xm_{Y\nu}+\partial_Ym_{X\nu}=0$ along
    $\TE$. Differentiating these three properties $j$ times in $s$ gives (1) for $f=1$, and the product
    rule gives the general case. Likewise $(\varphi_s^\ast L)\vert_{T\TE}$ has constant coefficients for
    every $s$, which gives (2). For (3) it suffices by continuity to consider $p\ne\pm q$. Then every
    $\nu\in E^\perp\oplus E^\perp$ is of the form $(Cp,Cq)$ with $C(E)\subset E^\perp$, and
    $[(Cp,Cq),Z]$ is a field of the same type as $Z$ for the matrix $\pm[C,B]$, which maps $E$ into
    $E^\perp$; hence it is normal along $\TE$. Since $Z$ is tangent and $(Cp,Cq)$ normal along the
    totally geodesic $\TE$, also $\nabla_Z(Cp,Cq)$ is normal there. Thus $m(\nabla_\nu Z,X)=0$ for
    $X\in T\TE$, likewise for $Z'$, and the product rule gives (3); the coefficients are constant since
    $Z,Z'$ are constant multiples of $\partial_\alpha\pm\partial_\beta$ along $\TE$.
\end{proof}

\begin{proposition}\label{commontori:prop:quadratic}
    There are a $C^6$-neighbourhood $\mathcal U$ of $g_0$ and $\varepsilon>0$ such that for every
    admissible background $g\in\mathcal U$ and $0\le\lambda,\mu\le\varepsilon$ the family $g_t$ satisfies
    $u^{(1)}=0$ on $\ZI$ and
    $$q\ge\tfrac C2\,\varrho\ \text{ on }\ZI,\qquad q=0\ \text{ and }\ b=\frac{\lambda\mu^2}{12}\ \text{ on }\widehat\Sigma .$$
\end{proposition}
\begin{proof}
    Put $L=\mathscr A+\lambda h$ and $m_t=g+tL+t^2K$, so that $g_t=\mathscr S_{\mu t}(m_t)$. Along every
    $\TE$ the tangent parts of $U,U^-,V$ are constant multiples of $\partial_\alpha\pm\partial_\beta$, so the
    first coefficient $L+\mu V^\flat\odot(U^-)^\flat$ of $g_t$ has constant coefficients on $T\TE$, and
    $u^{(1)}=0$ on $\ZI$.

    Let $P_s(p,q)=(e^{sB_1}p,e^{sB_1}q)$ be the flow of $V$. Fix $x_0\in\Sigma$ and a function $\chi$ near
    $x_0$ with zero normal differential along $\Sigma$ and $\chi=\frac{a_-}2(\alpha-\beta)+\mathrm{const}$ on
    $\Sigma$, so that $2d\chi=(U^-)^\flat$ on $T\Sigma$, and put $\Psi_v(y)=P_{-v\chi(y)}(y)$. For $y$ near
    $x_0$ let $r=-v\chi(y)$, $\hat m=P_r^\ast m_t$ and $j=P_r^\ast\big(m_t(U^-,\cdot)\big)$, where $r$ is held
    fixed in these pullbacks. Since $d\Psi_v=dP_r\circ(\Id-vV\otimes d\chi)$ and $dP_rV=V$, the definition
    of $\mathscr S_v$ gives at $y$
    $$\Psi_v^\ast\mathscr S_v(m_t)=(\Id+V\otimes\eta)^\ast\hat m,\qquad
      \eta=v\big(\tfrac12j-d\chi\big)-\tfrac12v^2j(V)\,d\chi .$$
    Since $\Psi_{\mu t}$ depends smoothly on $t$ and $\Psi_0=\Id$, the discussion before
    Lemma~\ref{commontori:lem:gzero} shows that the families $g_t$ and $\Psi_{\mu t}^\ast g_t$ have the same
    coefficient $q$ near $x_0$, and the same coefficient $b$ where $q=dq=0$.

    The first coefficient of $\Psi_{\mu t}^\ast g_t$ is
    $$L'=L+\mu\big(V^\flat\odot((U^-)^\flat-2d\chi)-\chi\,\mathcal L_Vg\big).$$
    It is null along $\Sigma$: for $\mathscr A$ and $h$ by Proposition~\ref{commontori:prop:opening} and
    Lemma~\ref{commontori:lem:rotation}(3), for the product since both of its factors vanish on $T\Sigma$,
    and for $\chi\mathcal L_Vg$ by Lemma~\ref{commontori:lem:rotation}(1). Hence $g+tL'$ keeps $\Sigma$
    totally geodesic and flat for all $t$ by Proposition~\ref{prelim:prop:flatsurfaces}(2), so $u$ and its
    differential vanish on $\widehat\Sigma$ for this family and every $t$
    (Proposition~\ref{prelim:prop:flatsurfaces}(1)). Consequently $\mathscr Q_g(L',L')$ vanishes on
    $\widehat\Sigma$ together with its differential along $\ZI$.

    On $T\TE$ the metric $\Psi_{\mu t}^\ast g_t$ restricts to
    $\hat m+2\hat m(V,\cdot)\odot\eta+\hat m(V,V)\eta^2$. By Lemma \ref{commontori:lem:rotation}(1),
    $P_r^\ast g$ induces $G_g$ on $\TE$, so the $t^2$-coefficient of $\hat m\vert_{T\TE}$ is
    $K\vert_{T\TE}-\mu\chi(\mathcal L_VL)\vert_{T\TE}$. Write $\hat m(V,\cdot)\vert_{T\TE}=n_0+tn_1+O(t^2)$
    and $\eta\vert_{T\TE}=t\eta_1+t^2\eta_2+O(t^3)$. These four coefficients vanish on $T\Sigma$: for
    $n_0,n_1$ since $V$ is normal to every $T_{P_sE_0}$ and $L(V,T\Sigma)=0$, and for $\eta_1,\eta_2$ since
    $2d\chi=(U^-)^\flat$ on $T\Sigma$, $P_s^\ast\big((U^-)^\flat\big)\vert_{T\Sigma}=\cos s\,(U^-)^\flat\vert_{T\Sigma}$
    and $L(U^-,T\Sigma)=g(U^-,V)=0$; the rotation identity follows by projecting $B_0$ to the rotated
    plane $P_sE_0$ and using (B2). Hence the extra $t^2$-coefficient
    $2n_0\odot\eta_2+2n_1\odot\eta_1+g(V,V)\eta_1^2$ is $O(\varrho)$ together with two angular derivatives.
    Further, $K\vert_{T\TE}=O(\varrho)$ by \eqref{commontori:eq:restriction}, $\mathcal L_V\mathscr A$
    vanishes on $T\TE$, and $h\vert_{T\TE}=a_+^2\langle B_0,J_E\rangle^2(d\alpha+d\beta)^2$, where
    $\langle B_0,J_E\rangle^2$ is stationary at $E_0$; hence $(\mathcal L_VL)\vert_{T\TE}$ has constant
    coefficients of size $O(\varrho^{1/2})$. Since $\chi\vert_\Sigma$ is affine, the angular Hessian of
    $\chi\vert_{\TE}$ is $O(\varrho^{1/2})$. Thus $\mathscr L$ of the $t^2$-coefficient is $O(\varrho)$, and
    together with the previous paragraph $q$ vanishes on $\widehat\Sigma$ with its differential.

    The coefficient $q$ is a $C^2$ function on $\ZI$ which depends continuously on $g$ in $C^6$ and on
    $\lambda,\mu$. For $(g,\lambda,\mu)=(g_0,0,0)$ it equals $\bar c(z)\abs{a_\perp}^2+\bar c(-z)\abs{b_\perp}^2\ge C\varrho$
    by Proposition~\ref{commontori:prop:opening}. By the previous paragraph the difference of the two
    coefficients vanishes on $\widehat\Sigma$ with its differential; since $\varrho$ is comparable to the
    squared distance from $\widehat\Sigma$, Taylor's formula bounds it by $o(1)\varrho$ near $\widehat\Sigma$,
    and away from $\widehat\Sigma$ the function $\varrho$ is bounded below. Hence $q\ge\frac C2\varrho$ for
    $\mathcal U$ and $\varepsilon$ small.

    Finally let $x_0$ have $p\ne\pm q$ and compute $b$ at $T_{x_0}\Sigma$ for
    $\Psi_{\mu t}^\ast g_t$ on the slice $\Gr_2(T_{x_0}M_N)$; by the above, this is $b$ for $g_t$. Since $L'$
    is null along $\Sigma$, the second fundamental form of $\Sigma$ is $O(t^2)$ and the first minimizing
    displacement $\bar w$ vanishes, so by the Gauss equation $b$ is $1/\det G_g=12$ times the
    $t^3$-coefficient of the curvature numerator of the metric induced on $\Sigma$. On $T\Sigma$ the terms
    with $\hat m(V,\cdot)$ and $\eta$ are $O(t^4)$, and $P_r^\ast\mathscr A$, $P_r^\ast h$, $P_r^\ast K$
    restrict to $0$, $\cos^2(r)h$, $O(r^2)$ with $r=-\mu t\chi$. Hence the induced metric is
    $$G_g+\lambda t\,h\vert_{T\Sigma}-\lambda\mu^2t^3\chi^2h\vert_{T\Sigma}+O(t^4).$$
    Since $G_g+\lambda t\,h\vert_{T\Sigma}$ has constant coefficients, $h\vert_{T\Sigma}=a_+^2(d\alpha+d\beta)^2$
    and $\chi_\alpha-\chi_\beta=a_-$, we get
    $$b=-12\lambda\mu^2\,\mathscr L\big(\chi^2h\vert_{T\Sigma}\big)(x_0)=12\lambda\mu^2a_+^2(\chi_\alpha-\chi_\beta)^2
      =12\lambda\mu^2a_+^2a_-^2=\frac{\lambda\mu^2}{12}.$$
    By continuity of $b$ on $\widehat\Sigma$ the same holds at $p=\pm q$.
\end{proof}

\begin{theorem}\label{commontori:thm:main}
    \begin{enumerate}
        \item For $N\in\{3,4,7,8\}$ the manifold $M_N=\bb S^{N-1}\times\bb S^{N-1}$ carries a metric
        of positive sectional curvature.
        \item For $N\in\{7,8\}$ this metric can be chosen such that its isometry group contains a
        subgroup isomorphic to $\SU(2)$.
    \end{enumerate}
\end{theorem}
\begin{proof}
    (1) Fix orthonormal $a,b\in\R^N$ and a unit vector $e\perp a,b$, and let $\mathcal U$ and $\varepsilon$ be as
    in Proposition~\ref{commontori:prop:quadratic}. By Proposition~\ref{commontori:prop:background} there is
    an admissible background $g\in\mathcal U$. Fix $0<\lambda,\mu\le\varepsilon$.
    Then $u^{(1)}=0$ on $\ZI$, $q\ge\frac C2\varrho\ge0$ on $\ZI$, and $\{q=0\}\subseteq\{\varrho=0\}=\widehat\Sigma$,
    where $b=\frac{\lambda\mu^2}{12}>0$. Proposition~\ref{commontori:prop:framework} shows that $g_t$ has
    positive sectional curvature for all sufficiently small $t>0$.

    (2) Let $N\in\{7,8\}$. We identify $\mathbb O=\mathbb H\oplus\mathbb H$ with the product
    $(x,y)(x',y')=(xx'-\bar y'y,\,y'x+y\bar x')$. For $v\in\mathrm{Sp}(1)$ the map $A_v(x,y)=(x,vy)$
    is an automorphism of $\mathbb O$, since $\overline{vy'}\,vy=\bar y'y$ and
    $(vy')x+(vy)\bar x'=v(y'x+y\bar x')$. Hence $A_v\in G_2$, and $A_v$ preserves the Cayley form, so
    $A_v\in\Spin(7)$; for $N=7$ we restrict $A_v$ to $\mathrm{Im}\,\mathbb O$. Thus $v\mapsto A_v$ is an
    injective homomorphism $\SU(2)\cong\mathrm{Sp}(1)\to H$. In the proof of (1) we choose
    $a,b,e\in\mathrm{Im}\,\mathbb H\oplus0$, which are fixed by every $A_v$, and as background one of
    the metrics $g=g_j$ from the proof of Proposition~\ref{commontori:prop:background}, with $j$ so large
    that $g_j\in\mathcal U$. Since $A_v\in H$, its
    diagonal action is an isometry of $\hat g_{s,\epsilon}$ by Step~(3) of Section~\ref{sec:step2}; it normalizes $H$ and
    $\Ad_{A_v}$ preserves $Q$, so it is an isometry of $\hat g_{s,\epsilon,\tau}$ by
    Lemma~\ref{cheeger:lem:deformationisometries}, hence of the background $g$. Since $A_v$ fixes
    $a,b,e$ and commutes with $\Phi$, Lemma~\ref{commontori:lem:vectortensor} and the definitions show
    that it preserves $z$, $\mathscr A$, $K$, $U$, $U^-$ and $V$, hence $h$ and $g_t$. Therefore
    $\{A_v\}$ acts effectively by isometries of $g_t$.
\end{proof}
\printbibliography
\end{document}